\documentclass{amsart}
\usepackage[english]{babel}
\usepackage{amsfonts}
\usepackage{amsmath,amsthm,amssymb,latexsym}
\usepackage{color}
\usepackage{graphicx}
\usepackage{tikz}
\usepackage{stmaryrd}
\usepackage{mathrsfs,upgreek}
\usepackage{enumerate}
\usepackage[all]{xypic}
\usepackage[hmargin = 3.5cm,vmargin = 3.5cm]{geometry}

\newtheorem{theorem}{Theorem}[section]
\newtheorem{lemma}[theorem]{Lemma}
\newtheorem{proposition}[theorem]{Proposition}
\newtheorem{corollary}[theorem]{Corollary}

\theoremstyle{definition}
\newtheorem{definition}[theorem]{Definition}
\newtheorem{remark}[theorem]{Remark}

\newtheorem{notation}[theorem]{Notation}
\newtheorem{claim}{Claim}

\newcommand{\op}[1]{\textrm{\upshape #1}}

\newcommand{\join}{\vee}

\newcommand{\meet}{\wedge}

\newcommand{\alg}[1]{{\textbf{\upshape #1}}}  %
\newcommand{\vv}[1]{\mathsf {#1}}

\renewcommand{\th}{\theta}

\newcommand{\sse}{\subseteq}

\newcommand{\vuc}[2]{#1_1,\dots,#1_{#2}}

\newcommand{\imp}{\rightarrow}

\newcommand{\rad}[1]{\rm{Rad}(\textbf{#1})}

\newcommand{\PHn}{\vv{PL_n}^+}
\newcommand{\PAn}{\vv{PL_n}}
\newcommand{\Max}{\operatorname{Max}}

\let\TextPolishL\L
\renewcommand{\L}{\ifmmode\text{\TextPolishL}\else\TextPolishL\fi}

\title{Triple representation of hoops with a WAjsberg-retract}

\author{Valeria Giustarini}

\begin{document}
\begin{abstract}
Lattice-ordered abelian groups are categorically equivalent to the class of $n$-liftings of cancellative hoops, which generates the variety $\PAn$. In this work, we investigate the variety $\PHn$ of $0$-free subreducts of $\PAn$-algebras and the relationship between these two varieties. In particular, we first provide a construction that freely adds a bottom element to algebras in $\PHn$ getting the corresponding algebra in $\PAn$. Then, as a main result of this work, we provide a categorical equivalence between the algebraic category $\PHn$ and a category of suitable triples, consisting of an $n$-Wajsberg hoop, a cancellative hoop, and an external implication connecting the two components. As a consequence, we obtain a weak Boolean product representation of arbitrary algebras in $\PHn$. Finally, we investigate the particular case of product hoops and characterize filters and congruences in terms of the corresponding components of the triples.
\end{abstract}
\maketitle

\section{Introduction}
The aim of this work is to deepen our understanding of the falsum-free fragment of some substructural logics whose equivalent algebraic semantics, in the sense of Blok and Pigozzi (\cite{BP89}), are connected with lattice-ordered abelian groups (abelian $\ell$-groups in what follows). Such algebras are of utter importance in the study of some classes of residuated structures; for instance they are both connected to MV-algebras, i.e\ the equivalent algebraic semantics of \L{}ukasiewicz logic (see \cite{CDM, Mundici86}) and cancellative hoops (see \cite{CignoliTorrensCH,BCGJT}). 
Given an axiomatic extension $\mathcal L$ of $\mathrm{FL}_{ew}$ with equivalent algebraic semantics $\vv L$, considering its falsum-free fragment amounts, on the algebraic side, to considering the variety of $0$-free subreducts of $\vv L$, denoted by $\vv L^+$ in what follows. Even though this passage is natural from the logical perspective, it raises questions that may be less immediate from the algebraic point of view. Indeed, once the constant $0$ is forgotten, the language becomes less expressive and therefore some results obtained by manipulation of terms may no longer be true.

Of particular interest for this work, the authors of \cite{AguzzoliFlaminioUgolini,BusanicheMarcosUgolini19,MontagnaUgolini2015} investigated the structure of certain classes of bounded residuated lattices arising from {\em generalized $n$-rotations} of residuated structures, $\vv{MVR}_n$ in what follows (see \cite{BusanicheMarcosUgolini19} for more details), obtaining representations by means of triples or quadruples, in the spirit of the one for Stone algebras due to Chen and Gr\"atzer (\cite{ChenGratzer}). Moreover, they lifted these representations to categorical equivalences. The goal of this work is to provide a triple representation for the algebras in some subvarieties of $\vv{MVR}_n^+$, inspired by the above-mentioned categorical equivalences. Importantly, to the best of our knowledge, this is the first triple representation for $0$-free residuated structures.

The first challenge is to understand under which conditions such a description can be obtained. Indeed, as explicitly pointed out by the categorical equivalence in \cite{BusanicheMarcosUgolini19}, an algebra in $\vv{MVR}_n$ can be described by means of its MV-skeleton, i.e.\ its largest MV-subalgebra, its radical, its rotation operator $\delta$ and an external operation called {\em external join} that intuitively represents the join between Boolean elements and elements belonging to the radical. In particular, both the radical and the MV-skeleton can be described by means of an MV-retraction term, which, in general, is not a positive term, meaning that it is not written in the $0$-free language. Therefore, a natural starting point for our investigation is to consider varieties in which the MV-retraction term can be expressed in the positive language.

Interestingly, generalized $n$-rotations of cancellative hoops where the rotation operator is constantly equal to $1$, i.e.\ $\delta(x)=1$ for any $x$, coincide with {\em $n$-liftings} of cancellative hoops $\alg \L_n \oplus \alg C$, i.e. the {\em ordinal sum} of the $(n+1)$-elements \L{}ukasiewicz chain $\alg \L_n$ and a cancellative hoop $\alg C$ (see \cite{FerreirimPhD, AglianoMontagna03} for more detail on ordinal sums). 
For any fixed $n$, these algebras are categorically equivalent to abelian $\ell$-groups, as follows from \cite{CignoliTorrens2000}. The algebraic properties underlying this connection turn out to be particularly relevant to this work. Indeed, they allow the MV-retraction term to be expressed in the positive language in the varieties $\PAn=\vv V(\alg \L_n \oplus \alg C_\omega)$ for any $n \in \mathbb N$, i.e.\ the varieties generated by $\alg \L_n \oplus \alg C_\omega$, as shown in \cite{GiustariniManfucciUgolini25} for the variety of product algebras, which corresponds to the case $n=1$, and more generally in \cite{AglianoManfucci26}. These results give us the primary inspiration for this work.

Let us denote by $\PHn$ the variety of $0$-free subreducts of $\PAn$. As a first result, we show that, starting from an algebra in $\PHn$, it is possible to freely add a bottom element to it, thereby obtaining the corresponding algebra in $\PAn$. Notice that this generalizes the analogous result for product algebras and product hoops in \cite{GiustariniManfucciUgolini25}. Another important consequence of the positive definability of the MV-retraction term is that it can be seen as a Wajsberg-retraction term for algebras in $\PHn$. Hence, for any algebra in $\PHn$, the Wajsberg skeleton is term-definable. This observation raises a broader structural question: is it possible to characterize algebras in $\PHn$ in terms of their radical and Wajsberg skeleton, in the spirit of the representations developed in \cite{BusanicheMarcosUgolini19, MontagnaUgolini2015}?

The main result of this paper provides a positive answer to this question through a representation of algebras in $\PHn$ by means of {\em good triples}. Such triples consist of an $n$-Wajsberg hoop, belonging to the variety generated by the $0$-free subreduct of the $(n+1)$-element \L{}ukasiewicz chain, a cancellative hoop, and an additional operation, which we call an \emph{external implication}, describing how the two components interact. In particular, this operation describes how the Boolean elements of the Wajsberg component interact with the elements of the cancellative component. We show that this description is categorical, in the sense that it accounts not only for the algebras themselves but also for the homomorphisms between them.

This categorical equivalence also provides a way to investigate the structure of these algebras beyond their representation in terms of triples. In particular, it leads to a description of arbitrary $\PHn$-algebras as weak Boolean products, extending the scope of analogous results previously obtained for free algebras in \cite{AglianoManfucci26,GiustariniManfucciUgolini25}. Moreover, it allows us to characterize filters and, consequently, congruences in terms of suitable pairs of filters (one of the skeleton and one of the radical), ``compatible'' with the external implication. Thus, the latter operation plays a central role not only in reconstructing the algebras, but also in understanding their internal structure.

The paper is organized as follows. Section~2 recalls the necessary background on residuated structures and hoops and the algebraic constructions that will appear in the rest of the work. In Section~3 we study how to freely recover algebras in $\PAn$ from algebras in $\PHn$, while in Section~4, the core of this work, we develop the representation by good triples of algebras in $\PHn$ and we lift this representation to a categorical equivalence. Section~5 discusses some structural consequences of this categorical equivalence.

\section{Preliminaries}
\subsection{Residuated lattices and hoops}
Lattice-ordered abelian groups, or abelian $\ell$-groups for short, are abelian groups with a lattice order, with the group operation distributing over the lattice operations. Here we will consider abelian $\ell$-groups as their term-equivalent analogue within the theory of (commutative) residuated lattices. For all the unexplained notions of universal algebra we refer to \cite{BurrisSank}, and for the theory of residuated lattices to \cite{GJKO}.

A {\em commutative residuated lattice} is an algebra $\alg A = (A, \cdot, \to, \land, \lor, 1)$ of type $(2, 2, 2, 2, 0)$ such that:
\begin{enumerate}
\item $(A, \cdot, 1)$ is a commutative monoid;
\item $(A, \land, \lor)$ is a  lattice;
\item the residuation law holds: $x \cdot y \leq z$ iff $y \leq x \to z$.
\end{enumerate}
We will often write $xy$ for $x \cdot y$, and $x^n$ for $x \cdot \ldots \cdot x$ ($n$ times). 
A commutative residuated lattice is: \emph{integral} if the monoidal unit $1$ is also the top of the lattice structure, {\em $0$-bounded} if there is an extra constant $0$ that is the bottom element of the lattice. In $0$-bounded structures we will consider a negation operator defined as $\neg x = x \to 0$, and with that a sum operation $x + y = \neg(\neg x \cdot \neg y)$. Then we also write $nx$ for $x + \ldots + x$ ($n$ times).

 Commutative residuated lattices are a variety (see \cite{BlountTsinakis}), that we denote with $\mathsf{CRL}$; we denote its subvariety of integral algebras by $\mathsf{CIRL}$, and sometimes we refer to the algebras therein as CIRLs. $0$-bounded commutative integral residuated lattices will be abbreviated as BCIRLs, while their variety is usually denoted with $\mathsf{FL}_{ew}$, since they are the equivalent algebraic semantics of the Full Lambek Calculus with the structural rules of exchange and weakening (see the textbook reference \cite{GJKO} for the connection between residuated structures and substructural logics).

In this framework, abelian $\ell$-groups can be defined as commutative residuated lattices satisfying: 
\begin{equation*}
	x(x \to 1) = 1.
\end{equation*} 
Given an abelian $\ell$-group $\alg G$, its \emph{negative cone} $\alg G^-$ is the integral residuated lattice with domain $G^- = \{x \in G: x \leq 1\}$, and with operations defined starting from the ones of $\alg G$ as $x * y = x *_{G} y$ for $* \in \{\cdot, \land, \lor\}$ and $x \to y = (x \to_G y) \land 1$ for all $x, y \in G^-$. Negative cones of $\ell$-groups constitute a variety $\mathsf{LG}^-$ that can be axiomatized relatively to $\mathsf{CIRL}$ by divisibility:
\begin{equation}\tag{div}
	x \meet y=x(x \to y)
\end{equation} 
and cancellativity, expressed by the following identity:
\begin{equation}\tag{canc}
	x \to xy=y.
\end{equation}
We remark that satisfying the divisibility equation is equivalent to saying that the order $\leq$ induced by the lattice operations is the inverse divisibility ordering, that is, $x \leq y$ if and only if there exists $z$ such that $x = y z$. 

Both $\mathsf{LG}$ and $\mathsf{LG}^-$ are \emph{semilinear} varieties, i.e. they are generated by totally ordered algebras. In fact, they are generated respectively by $\alg Z$ and its negative cone $\alg Z^-$, where $\alg Z$ is the residuated lattice $\alg Z = (\mathbb{Z}, +, \ominus, \min, \max, 0)$ given by the integers where the product is the sum, the unit is $0$, the implication is the difference ($x \ominus y = y - x$), and the ordering is the usual one.

Semilinearity in CIRLs is characterized by the prelinearity equation:
\begin{equation}\tag{prel}
	(x \to y) \join (y \to x)=1.
\end{equation}
Observe that in CIRLs that satisfy divisibility the meet operation can be defined by means of product and implication (by the very definition of divisibility), and it is well-known that if we add prelinearity as well, then also the join can be rewritten by means of $\{\cdot, \to\}$ as
\begin{equation*}
	x \join y =((x \to y) \to y) \meet ((y \to x) \to x).
\end{equation*}
Thus such algebras can be written in the reduced language of \emph{hoops}, $\{\cdot, \to, 1\}$, and are in fact usually called \emph{basic hoops}.

More precisely, a {\em hoop} is an algebra $\alg A=(A, \cdot, \to, 1)$ of type $(2,2,0)$ such that $(A, \cdot, 1)$ is a commutative monoid and for all $x,y,z \in A$,
$$x \to x=1; \quad x(x \to y)=y(y \to x); \quad xy \to z=x \to (y \to z).$$
These algebraic structures were first introduced in an unpublished manuscript by B\"uchi and Owens and later investigated in particular in \cite{FerreirimPhD,BF00,AglianoFerrerimMontagna2007}. 
In a hoop the relation defined by 
$$a\leq b \mbox{ if and only if } a \to b=1 $$
is a partial order that is not in general a lattice order but a $\land$-semilattice order; the meet operation can be defined as 
 $x \land y = x(x \to y)$. In fact, hoops could be defined as divisible commutative integral residuated $\land$-semilattices. See \cite{BF00,AglianoFerrerimMontagna2007} for more details on the theory of hoops.

We call {\em cancellative hoops} basic hoops satisfying cancellativity, we denote their variety with $\mathsf{CH}$. Cancellative hoops are term-equivalent to negative cones of $\ell$-groups; for simplicity, in what follows we will be  speaking of cancellative hoops instead of negative cones of $\ell$-groups.
Other relevant varieties of hoops are given by {\em G\"odel hoops}, that are basic hoops satisfying idempotency:
\begin{equation*}
	x^2 = x,
\end{equation*} and Wajsberg hoops. A \emph{Wajsberg hoop} is a hoop which further satisfies
\begin{equation*}
(x \to y) \to y=(y \to x) \to x.	
\end{equation*}
We will denote with $\mathcal{MV}^+$ the associated variety.
Finally, a \emph{generalized Boolean algebra} is an idempotent Wajsberg hoop (thus it is also a G\"odel hoop).
Any cancellative hoop is also a Wajsberg hoop, and all Wajsberg hoops are basic hoops. Notice once again that all these varieties are term-equivalent to varieties of CIRLs. 

Let us now move to $0$-bounded hoops, which are particularly relevant in the realm of many-valued logics in H\'ajek's framework \cite{Ha98}. 
Starting again from residuated lattices, a {\em BL-algebra} is a BCIRL that further satisfies divisibility and prelinearity; BL-algebras can once again be seen in the reduced signature, in this case of $0$-bounded hoops, $\{\cdot, \to, 0, 1\}$. BL-algebras constitute a variety, $\mathsf{BL}$, that is the equivalent algebraic semantics in the sense of Blok-Pigozzi of H\'ajek's basic logic, the logic of continuous t-norms \cite{CEG2000}. The most relevant subvarieties of $\mathsf{BL}$ are MV-, G\"odel, and product algebras.
MV-algebras are BL-algebras satisfying involutivity:
\begin{equation*}
	x = \neg\neg x;
\end{equation*}
G\"odel algebras are BL-algebras satisfying idempotency;
product algebras constitute the subvariety $\vv P$ of BL-algebras satisfying the following identity:
\begin{equation*}
\neg x \join ((x \to (x \cdot y))\to y)=1,
\end{equation*}
which in chains (i.e., totally ordered algebras) corresponds to cancellativity for non-zero elements.
Adding the equation $x \lor \neg x = 1$ to any of these varieties defines the variety of Boolean algebras $\mathsf{BA}$ in this signature. The latter can equivalently be defined as BCIRLs where $x \cdot y = x \land y$ and $x \to y = \neg x \lor y$.
\begin{proposition}
Basic hoops, Wajsberg hoops, G\"odel hoops, and generalized Boolean algebras are the $0$-free subreducts of, respectively, BL-algebras, MV-algebras,  G\"odel algebras, and Boolean algebras. 
\end{proposition}
Cancellative hoops in turn are not the subreducts of a variety of bounded hoops; indeed cancellativity implies that there are no nontrivial bounded (and in particular no finite) models. 

Two subvarieties of MV-algebras and Wajsberg hoops will play a fundamental role in the rest of the paper. Finite chains, i.e. totally ordered algebras, in MV-algebras can be represented as particular subalgebras of the standard MV-algebra 
$$
[0,1]_{\L}=\{[0,1], \cdot_{\L}, \to_{\L}, \min, \max, 0, 1\}
$$
where  $x \cdot_{\L} y = \max\{0, x+y-1\}$, $x \to_{\L} y =\min(1, 1-x + y)$. For $n \in \mathbb N$ with $n\geq 1$, the $n+1$-valued MV-chain $\alg \L_n$, is the subalgebra of $[0,1]_{\L}$ having as domain 

$$
\L_n = \big \{0, \frac{1}{n}, \dots , \frac{n-1}{n}, 1 \big \}.
$$
We will instead denote with $\alg L_n^+$ the $0$-free reduct of the algebra $\alg \L_n$.
For $n \geq 1$, we denote with $\vv{MV}_n$ the variety generated by $\alg \L_n$ and with $\vv{MV}_n^+$ the one generated by $\alg L_n^+$. Note that this is a subvariety of Wajsberg hoops. Both $\vv{MV}_n$-algebras and $\vv{MV}_n^+$-algebras will have a fundamental role in what follows. 
With respect to their structure theory, all the algebras we have introduced are quite well behaved. In particular, they are congruence permutable and 1-regular, that is, the congruences are totally determined by their $1$-blocks (i.e., the equivalence class of $1$), which we will call {\em congruence filters} (or {\em filters} for short). It can be shown that a filter of a hoop (or a CIRL) $\alg A$ is a nonempty subset of $A$ closed under multiplication and upward.

Filters form an algebraic lattice isomorphic with the congruence lattice of $\alg A$ and if $X \sse A$ then the filter generated by $X$ in $\alg A$ is
\begin{equation*}\label{eq:fil}
\op{Fil}_\alg A(X) = \{a \in A : x_1\cdot \ldots \cdot x_n \le a, \text{for some $n \in \mathbb N$ and $\vuc xn \in X$}\};
\end{equation*}
We will drop the subscript $\alg A$ whenever there is no danger of confusion.
The isomorphism between the filter lattice and the congruence lattice is given by the maps:
\begin{align*}
& \th \longmapsto 1/\th = \{a \in A: (a,1) \in \theta\}\\
& F \longmapsto \th_F = \{(a,b): a \imp b,\ b \imp a \in F\},
\end{align*}
where $\th$ is a congruence and $F$ a filter. In what follows, if $F = 1 /\theta$ is a filter of an algebra $\alg A$, we shall write the corresponding quotient with either $\alg A/\theta$ or $\alg A/F$.
We call a filter $F$ \emph{maximal} if it is not properly contained in any proper filter. Moreover, we call \emph{radical} of an algebra $\alg A$ the intersection of its maximal filters. The radical is a filter itself, and it is the domain of a CIRL with the operations inherited from $\alg A$, which we will denote by $\rad A$.

In the next subsection we focus on the structure arising from a special algebraic construction that enables one to add a bound to unbounded structures and that preserves all the categorical properties.

\subsection{A special class of generalized $n$-rotations}
%
%
In this section we introduce the context of the classes of structures that are the main focus of this work. 
The {\em generalized $n$-rotation} construction was introduced in \cite{BusanicheMarcosUgolini19} and was inspired by ideas in \cite{CT06, AguzzoliFlaminioUgolini}. It generalizes both the (dis)connected rotation construction introduced by Jenei in \cite{Jenei03,Jenei00} for semigroups and the $n$-lifting construction, which is given by the ordinal sum of an $n+1$-elements MV-chain and a $\vv{CIRL}$ (see \cite{BusanicheMarcosUgolini19} for more details). Let us denote with $\vv{MVR}_n$ the variety generated by disconnected $n$-rotations of residuated lattices. Notice that given a $\vv{CIRL}$ $\alg R$, the $n$-lifting of $\alg R$ can be seen either as $\alg \L_n \oplus \alg R$ or as the $n$-generalized rotations where the rotation operator $\delta$ is such that for any $x \in R$, $\delta(x)=1$. For a pictorial intuition, you can see the following picture.

\begin{center}

\begin{tikzpicture}[line cap=round]
\fill (0,3.5) circle (2pt);
\node[above=6pt] at (0,3.5) {$(1,1)$};

\draw (-0.9,2.1) -- (0,3.5) -- (0.9,2.1);
\draw[densely dotted] (-0.9,2.1) -- (0.9,2.1);

\node at (0,2.75) {$R$};

\fill (0,1.65) circle (2pt);
\fill (0,1.40) circle (0.8pt);
\fill (0,1.16) circle (0.8pt);
\fill (0,0.92) circle (0.8pt);
\fill (0,0.68) circle (2pt);
\fill (0,0.22) circle (2pt);

\node[below=6pt] at (0,0.22) {$(0,1)$};

\draw (0.30,1.65) -- (0.48,1.65)
      -- (0.48,0.68) -- (0.30,0.68);

\node[right=6pt] at (0.48,1.165) {$n-1$};

\end{tikzpicture}
\end{center}

Notice that if a variety $\vv V$ is a subvariety of $\vv{MVR}_n$, then it admits an {\em MV-retraction term}, i.e. a unary term $t(x)$ in the language of $\vv{BCIRL}$ such that for every algebra $\alg A \in \vv V$, the interpretation of $t$ in $\alg A$ defines a retraction from $\alg A$ onto its {\em MV-skeleton} $\vv{M}(\alg A)$, which is the biggest subalgebra of $\alg A$ that is an MV-algebra. 
These notions are particularly relevant in varieties generated by generalized $n$-rotations because this implies that such algebras are characterized by their radical, their MV-skeleton, an operator that intuitively defines the join between some elements of the MV-skeleton and the radical and a rotation operator as we will discuss more in detail later on (but see \cite{UgoliniPhD} and \cite{BusanicheMarcosUgolini19}). 

\begin{definition}
	Let $\vv V$ be a variety of CIRLs; a {\em term-defined rotation operator} for $\vv V$ is a unary term $\delta(x)$ in the language of CIRLs that defines a rotation operator for each $\alg A$ in $\vv V$.
	
Moreover, we say that a variety of BCIRLs $\vv V$ is a {\em term-defined variety of generalized rotations} if $\vv V$ is generated by generalized rotations such that the rotation operator is a fixed term-defined rotation $\delta(x)$. 
\end{definition}
The only two term-defined rotation operators for all varieties of $\vv{CIRL}$s are $\delta(x)=x$ and $\delta(x)=1$; the variety generated by the $n$-liftings of cancellative hoops are term-defined varieties.

In particular, we observe that, in term-defined varieties of generalized $n$-rotations, the radicals of the algebras in $\vv V$ constitute a variety of CIRLs; we observe that the latter property does not hold in general (see \cite[Example 2.6]{AglianoUgolini23}). Given a variety $\vv V$, we call the {\em radical class of $\vv V$} and denote it with $\vv R_{\vv V}$ the class
\begin{equation*}
	\vv R_{\vv V}= \{{\rm Rad}(\alg A): \alg A \in \vv V\}.
\end{equation*}

\begin{proposition}[{\cite[Proposition 2.10]{AglianoUgolini23}}]
	Let $\vv V$ be a term-defined variety of generalized rotations. The radical class of V is a variety.
\end{proposition}
We also recall that in a variety with a MV-retraction term $t$ the radical of an algebra $\alg A \in \vv V$ is defined by:
\begin{equation*}\label{eq:radical}
	{\rm Rad}(\alg A) = \{x \in A: t(x) = 1\}.
\end{equation*}
while the MV-skeleton is given by
\begin{equation*}
	{\rm M}(\alg A) = \{x \in A: t(x) = x\} = \{t(x): x \in \alg A\}.
\end{equation*}

In this work, we would like to focus our attention on a special class of varieties generated by $n$-liftings, i.e.\ the one generated by the $n$-liftings of cancellative hoops. Indeed it can be shown that the generators of such variety are very special since they are in correspondence with abelian $\ell$-groups. Indeed:

\begin{lemma}
	The following algebraic categories are equivalent: $\vv{LG}$, $\vv{LG}^-$ and $n$-liftings of cancellative hoops.
\end{lemma}
Thus, $n$-liftings of cancellative hoops have the same categorical properties as abelian $\ell$-groups. Let us denote with $\PAn$ the variety generated by $n$-liftings of cancellative hoops; notice that it is not difficult to see that $\PAn=\vv V(\alg \L_n \oplus \alg C_\omega)$. We will also mainly focus on the class of their $0$-free subreducts, which we denote by $\PAn^+$ which coincides with the variety generated by $\alg \L_n^+ \oplus \alg C_\omega$.

\subsection{The varieties of $\PAn$-algebras}
Fix an $n \in \mathbb N$. 
In this section, we would like to focus on the variety $\PAn$, which we recall that it is the variety generated by $n$-liftings of cancellative hoops. 
First of all, observe that since $\PAn$ is a variety of generalized $n$-rotation, it admits a MV-retraction term $\gamma_n$, which, as shown in \cite{BusanicheMarcosUgolini19}, it coincides with the double negation. 
Thus, given $\alg A \in \PAn$, it is possible to define the following two sets 

$$
\vv M(A)=\{x \in A \ | \ \neg \neg x = x \} \qquad \vv C(A)=\{ x \in A \ | \ \neg \neg x= 1 \}=\gamma_n^{-1}\{1\}.
$$
In particular, $\vv M(A)$ is the universe of the $\vv{MV}_n$-algebra $\vv M(\alg A)$ having as operations the ones of $\alg A$ restricted to $\vv M(A)$ while $\vv C(A)$ is the domain of the algebra $\vv C(\alg A)$ which has as operations the ones of $\alg A$ restricted suitably. In particular, $\vv C(\alg A)$ is the radical of $\alg A$ and it is a cancellative hoop. 
Let then $x \in  A$; it can be shown that $x$ can be written as a conjunction between its cancellative and MV-parts. Since $\PAn$ is a subvariety of $\vv{BL}_n$, the following lemma follows from \cite{BusanicheMarcosUgolini19}. 
\begin{lemma}
	Let $\alg A \in \PAn$; then for any $x \in A$, 
	$$
x= \neg \neg x\meet (\neg \neg x \to x)
$$
where $\neg \neg x$ is the MV-part of $x$ and $\neg \neg x \to x$ is its cancellative part.
\end{lemma}

 Thus, if we identify the MV and cancellative part of $x$ with $m(x)$ and $c(x)$, by the previous lemma every element $x \in \alg A$ can be written as
$$
x=m(x)\meet c(x).
$$ 
Importantly, in $\PAn$ algebras it is possible to equivalently define $m(x)$ and $c(x)$ in the $0$-free language. This ensures that $m(x)$, positively written, is a $\vv{MV}^+$-retraction term for any algebra in $\PHn$ and every element $x$ in that algebra is a meet of its $\vv{MV}^+$ and cancellative parts.
\begin{lemma}\label{lemma: positivity of m and c}
Given $\alg A \in$ $\PAn$, 
$$ m(x)=(x^{n} \to x^{n+1}) \to x, \qquad c(x)=x^n \to x^{n+1} $$
\end{lemma}
\begin{proof}
It suffices to show that the two identities hold in the generating algebra.
Take $x \in \alg  \L_n\oplus \alg C_\omega$; then either $x \in \alg \L_n\setminus \{1\}$  or $x \in\alg C_\omega$.
If $x \in \alg \L_n\setminus \{1\}$, then 
$$
m(x)=x \qquad (x^{n}\to x^{n+1}) \to x=1 \to x=x
$$ 
and 
$$
c(x)=1 \qquad x^{n}\to x^{n+1}=1.
$$
since $x^n=x^{n+1}=0$.
If $x \in \alg  C_{\omega}$, then 
$$
m(x)=1 \qquad (x^{n}\to x^{n+1}) \to x=x \to x=1,
$$ 
and 
$$
c(x)=x \qquad x^{n}\to x^{n+1}=x
$$
since by cancellativity $x^{n}\to x^{n+1}=x$.
\end{proof}
The definition of the term $m(x)=(x^n \to x^{n+1})\to x$ follows from \cite{AglianoManfucci26}.

In \cite{BusanicheMarcosUgolini19}, the authors showed that any algebra in $\vv{MVR}_n$ can be described starting from its MV-skeleton, its radical, its rotation operator and an additional operation that intuitively represents the join between the Boolean elements of the algebra and the elements of the radical. We call this operation {\em external join} and we will denote it by $\join_e$. 

Interestingly, this lifts to a categorical equivalence between the algebraic category of generalized $n$-rotations, $\vv{MVR}_n$ for short and the one of {\em n-quadruples} $\mathcal Q$. To define the category $\mathcal Q$, we first need to describe its objects and morphisms.
 
 \begin{definition}\label{def: definition of n-quadruples and external join}
We say that $\alg Q=(\alg M,\alg R, \join_e, \delta)$ is an {\em n-quadruple} if $\alg M \in$ MV$_n$, $\alg R$ is a residuated lattice, $\delta: \alg R \longrightarrow \alg R$ is a rotation operator and  $\join_e$ is the external join, i.e. a map from $\vv{B}(\alg M) \times \alg R$ to $\alg R$, where $\vv B(\alg M)$ is the Boolean skeleton of $\alg M$, i.e.\ the biggest subalgebra of $\alg M$ which is a Boolean algebra, such that: 
\begin{itemize}
\item [(V1)] For a fixed $b \in \vv B( M)$ and $r \in  R$, the map $h_b(x)=b \join_e x$ is an endomorphism of $\alg R$ and the map $k_r(x)=x \join_e r$ is a lattice homomorphism from (the lattice reduct of) $\vv B(\alg M)$ and (the lattice reduct of) $\alg R$;
\item [(V2)] $h_0$ is the identity on $\alg R$ and $h_1$ is constantly equal to $1$;
\item [(V3)] for all $b, b' \in \vv B(M)$ and for all $r, r' \in  R$, $h_b(r)\join h_{b'}(r')=h_{b \join b'}(r \join r')=h_b(h_{b'}(r \join r'))$;
\item [(V4)] for all $b \in \vv B( M)$ and $r, r' \in  R$, $h_b(r)\cdot r'=h_{\neg b}(r')\meet h_b(r \cdot r')$.
\end{itemize}
\end{definition}
Regarding the morphisms, 
\begin{definition}
Given two $n$-quadruples $\alg Q=(\alg M, \alg R, \join_e , \delta)$ and $\alg Q'=(\alg M', \alg R', \join_e', \delta')$ the map $(f, g): \alg Q \to \alg Q'$ is said to be a {\em good morphism pair} if $f: \alg M \to \alg M'$ is a homomorphism of $\vv{MV}_n$ algebras, $g: \alg R \to \alg R'$ is a residuated lattice homomorphism satisfying $g \circ \delta = \delta ' \circ g$ and for any $b \in \vv B(\alg M)$ and $r \in R$, $g(b \join_e r)= f(b)\join_e' g(r)$. We call this last condition {\em compatibility condition}. 
\end{definition}
Hence, $\mathcal Q$ would be the category having as objects the $n$-quadruples and as morphisms the good morphism pairs. 

Let $\alg A \in \vv{MVR}_n$, the quadruple $$(\gamma_n[\alg A], \gamma_n^{-1}\{1\}, \join , \delta)$$ where $\gamma_n$ is the MV-retraction term of $\alg A$, $\gamma_n[\alg A]$ is its MV-skeleton, $\gamma_n^{-1}\{1\}=\vv{Rad}(\alg A)$ which is a residuated lattice, $\join$ is the restriction of the join operation of $\alg A$ to $\vv B (\gamma_n[A]) \times R$ and $\delta $ is the rotation operator, is a $n$-quadruple.
 Moreover, if $f: \alg A \to \alg B$ is an $\vv{MVR}_n$ homomorphism, then the pair $(f_{|_{\vv M(\alg A)}}, f_{|_{\vv C(\alg A)}})$ is a good morphism pair. 

For the converse direction, let $\alg Q=(\alg M, \alg R, \join_e, \delta)$ be an $n$-quadruple. Let $h_b(x)=b \join_e x$; then one can define the following equivalence relation on $M \times R$: for any $(m,r), (m',r') \in M\times R$, $(m,r)\sim (m',r') \mbox{ if and only if }$


 

\begin{equation*}\label{eq: rel equivalence for quadruple}\tag{equiv}
 m=m' \mbox{ and }h_{\neg \nabla(m)}(r) \meet h_{\Delta(m)}(\delta(r))=h_{\neg \nabla(m)}(r') \meet h_{\Delta(m)}(\delta(r')),
\end{equation*}
where $\Delta_n(x)=(\neg (\neg x)^n)^2$ and $\nabla_n(x)=\neg (\neg x^n)^2$.
It can be shown that $\alg M \otimes_{\join_e}^{\delta} \alg R$ is an $\vv{MVR}_n$-algebra  having universe $M \times R/ \sim$ and operations suitably defined (see \cite{BusanicheMarcosUgolini19} for more details). Moreover, given a good morphism pair $(f, g): (\alg M, \alg R, \join_e,\delta) \to (\alg M', \alg R', \join_e', \delta')$, the corresponding $\vv{MVR}_n$-homomorphism is given by the map $h: \alg M \otimes_e^\delta \alg R \to \alg M '\otimes_e^{\delta'} \alg R'$ such that 
$$
h([m,r])=[f(m), g(r)].
$$

Since the algebraic category of $\PAn$ is a subcategory of the algebraic category $\vv{MVR}_n$, restricting the above defined categorical equivalence, one gets that $\PAn$ is categorical equivalent to the category $\mathcal Q_C$, which is the subcategory of $\mathcal Q$ such that $\alg R$ is a cancellative hoop and $\delta$ is the rotation operator constantly equal to $1$; let us denote it with $\delta_L$. Notice that in this case, in order to construct a $\PAn$ algebra starting from an $n$-quadruple, the equivalence relation (equiv) defined above simplifies. Indeed, since the rotation operator in this case is constantly equal to $1$, we have that the pairs $(m,c), (m',c')\in M \times C$ are equivalent iff 

$$
 m=m' \mbox{ and } h_{\neg \nabla(m)}(c)=h_{\neg \nabla(m)}(c') 
$$
Thus, given the $n$-quadruple $(\alg M, \alg C, \join_e, \delta_L)$, the associated $\PAn$-algebra $\alg M \otimes_e^{\delta_L} \alg C$ is the algebra having as domain $M \times C/\sim$ and given $[m,c], [m',c'] \in M \times C / \sim$, 
\begin{small}
\begin{align*} 
	&[m,c]\otimes [m',c']=[m \cdot m', h_{b \join \neg b'}(c' \to c)\meet h_{b' \join \neg b}(c \to c')\meet h_{\neg b \meet \neg b'}(c \cdot c')]\\
	&[m,c]\Rightarrow [m',c']=[m \to m', h_{\neg b \meet \neg b'}(c \to c')]\\
	&[m,c] \sqcap [m',c'] = [m \wedge m', h_{\Delta_n(m)\vee\Delta_n(m')}(c\vee c') \wedge h_{b\vee\neg\Delta_n(m')}(c) \wedge h_{\neg\Delta_n(m)\vee b'}(c') \wedge h_{\neg b\vee\neg b'}(c\wedge c')],\\
&[m,c] \sqcup [m',c'] = [m \vee m', h_{b\vee b'}(c\wedge c') \wedge h_{b\vee\neg b'}(c') \wedge h_{\neg b\vee b'}(c) \wedge h_{\neg b\vee\neg b'}(c\vee c')].
\end{align*}
\end{small}
where $b=b(m)$ and $b'=b(m')$.
 
Notice that in an $n$-lifting of a residuated lattice $\alg R$,  
\begin{align*}
	\nabla_n(x)=\left \{ \begin{array}{ll}
		1 &\mbox{ if } x \in \{1\} \times R\\
		0 & \mbox{ otherwise } 
	\end{array}
	\right.
\end{align*}

Nicely, in $\PAn$, the term $\nabla_n(x)$ can be written in the $0$-free language. Indeed, 
\begin{lemma}\label{lemma: positivity of boolean elements in PAn}
	Let $\alg A \in \PAn$; then for any $x \in A$, 
	$$
	\nabla_n(x)= m(x)^n
	$$
\end{lemma}
\begin{proof}
	It suffices to show that the above equality holds on the generating algebra $\alg \L_n \oplus \alg C_\omega$. If $x \in \L_n\setminus \{1\}$, then $\nabla_n(x)=0$ and $m(x)^n=x^n=0$ since $\alg \L_n$ is $n$-potent. If instead $x \in C_\omega $, then $\nabla_n(x)=1$ and $m(x)^n=1^n=1$.
\end{proof}
\begin{remark}\label{rem: the boolean part of MV-elements}
	As shown in \cite{BusanicheMarcosUgolini19}, for any $m \in \vv M(\alg A)$, $b(m)$ is the greatest Boolean element below $m$ and, in particular, $b(m)=m^n=\nabla_n(m)^n$. Moreover, since if $b \in \vv B(\alg A)$ $m(b)=b$, we have that $\vv B(\vv M(\alg A))=\vv B(\alg A)$.
\end{remark}

\section{Constructing $\PAn$-algebras from their $0$-free subreducts}

Fix again $n \in \mathbb N$. Recall that we denote by $\PHn$ the class of $0$-free subreducts of $\PAn$ algebras. In this section, we would like to see how to construct freely a $\PAn$-algebra starting from its $0$-free subreduct. In particular, we will see that the categorical equivalence between $\PAn$ and $\mathcal Q_C$ plays a central role in the construction. Notice that since $\vv {PL}_1$ coincides with the variety of product algebras and $\vv{PL}_1^+$ with the one of product hoops, the results in this section generalize the ones in \cite{GiustariniManfucciUgolini25}. 

Let $\alg S \in \PHn$; then recall that, since $m(x)$, positively written, is an $\vv{MV}^+$-retraction term, the sets 
$$
\vv M(S)=\{m(x)\ | \ x \in S\}, \qquad \vv C(S)=\{c(x) \ | \ x \in S\}
$$
are, respectively, the domains of the $\vv{MV}^+$-skeleton of $\alg S$, $\vv M(\alg S)$, which is the biggest Wajsberg subualgebra of $\alg S$ and of the radical of $\alg S$, $\vv C(\alg S)$, which is a cancellative hoop.



\begin{lemma}\label{lemma: cancellative and MV-components in PHn algebras}
Let $\alg S \in \PHn$, then $\vv M(\alg S)$ is a $\vv{MV}_n^+$ algebra and $\vv C(\alg S)$ is a cancellative hoop.
\end{lemma}
\begin{proof}
	It follows directly from the above observations.
\end{proof}
%
%
%
Notice also that if $\alg S \in \PHn$, then by Remark \ref{rem: the boolean part of MV-elements} and Lemma \ref{lemma: positivity of boolean elements in PAn}, one can define the following subset:
$$
\vv B(S)=\{ x \in S \ | \ x=\nabla_n(x)\}.
$$
If we let $\vv B(\alg S)$ be the algebra having as domain $\vv B(S)$ and as operations the ones of $\alg S$ restricted to $\vv B(S)$, then it can be easily shown that it is a generalized Boolean algebra. Indeed, since $\alg S$ is the $0$-free subreduct of a $\PAn$ algebra $\alg A$, it is not hard to see that $\vv B(\alg S)$ is the $0$-free subreduct of $\vv{B}(\alg A)$. Moreover, 
\begin{lemma}
	Let $\alg S \in \PHn$, then $\vv B(\alg S)= \vv B(\vv M(\alg S))$.
\end{lemma}
\begin{proof}
	The proof follows from Remark \ref{rem: the boolean part of MV-elements}.
\end{proof}
Given $\alg S \in \PHn$, our next goal is to understand how to construct the $\PAn$-algebra of which $\alg S$ is a generating subreduct. In order to construct such algebra, we will make use of the full power of the categorical equivalence between $\PAn$ and $\mathcal Q_C$ recalled in Section 2. In particular, we would like to obtain a special $n$-quadruple starting from the algebra $\alg S$ and then use the categorical equivalence in order to reconstruct the associated $\PAn$-algebra.

Thus, our first goal is to understand how to define an $n$-quadruple starting from an algebra $\alg S$ in $\PHn$. Notice that $\vv C(\alg S)$ is a cancellative hoop but $\vv M(\alg S)$ is an $n$-Wajsberg hoop. Hence, we first need to understand how to construct an $\vv{MV}_n$ algebra starting from an algebra in $\vv{MV}_n^+$.
 To do so, we use the MV-closure construction introduced in \cite{ACV2010}. Let $\alg A$ be a Wajsberg hoop, then its {\em MV-closure} is the MV-algebra $\mathcal{ MV}(\alg A)$ with domain $A \cup A^*$, with $A^* = \{a^* : a \in A\}$ and the operations extending those of $\alg A$ in the following way:
$$a \cdot b^* = (a \to b)^*; \quad a^* \cdot b^* = (a \oplus b)^*;$$
$$a \to b^* = (a \cdot b)^*; \quad a^* \to b = a \oplus b; \quad a^* \to b^* = b \to a$$
where $a \oplus b = (a \to ab) \to b$.
Notice that the negation is then such that $\neg a = a^*$, $\neg (a^*) = a$, and then $\mathcal {MV}(\alg A)$ is the disjoint union of $A$ and $\neg A = \{\neg a: a \in A\} = A^*$. Moreover, it can be shown that $\alg A$ is a maximal filter for $\mathcal{MV}(\alg A)$. In particular, in \cite{ACV2010}, the authors showed that the MV-closure construction is free, i.e. if one starts with a free Wajsberg hoop, then what you get is a free MV-algebra. 

Thus, given $\alg S \in \PHn$, let $$\overline{\vv {M}}(\alg S)=\mathcal{MV}(\vv M(\alg S))$$ which is an $\vv{MV}_n$-algebra of which $\vv M(\alg S)$ is its maximal filter (see \cite{ACV2010}).
Moreover, for any $b \in \vv B(\vv{MV}(\alg S))$ and $c \in \vv C(\alg S)$, let
\begin{displaymath} b \join_S c =
\left\{
\begin{array}{l}
b \join c \mbox{ if } b\in \vv{B}(\alg S)\\
\neg b \to c \mbox { otherwise}
\end{array}
\right.
\end{displaymath}
Notice that the map $\join_S:\vv{B}(\overline {\vv M}(\alg S)) \times \vv C(\alg S) \longrightarrow \vv C ( \alg S)$, and it is well defined since $\vv C(\alg S)$ is upward closed.
\begin{remark}\label{rem: maximal filter of the mv-closure of the boolen skeleton}
	Notice that $\vv B(\vv M(\alg S))$ is a generalized Boolean algebra, i.e. the $0$-free subreduct of a Boolean algebra. In particular, it is an idempotent Wajsberg hoop. Thus, $\mathcal{MV}(\vv B(\vv M(\alg S)))$ is a Boolean algebra of which $\vv B(\vv M(\alg S))$ is a maximal filter. Notice also that by definition of the MV-closure construction, $\mathcal{MV}(\vv B(\vv M(\alg S)))\cong \vv B(\mathcal{MV}(\vv M(\alg S)))$ since it is not difficult to see that both algebras have domain $\vv B(\vv M(S))\times \{0,1\}$.
\end{remark}


Keeping in mind such observations, we can define the following binary operations  as follows:

\begin{lemma}
Let $\alg S \in \PHn$; then $(\overline{ \vv {M}}(\alg S), \vv C(\alg S), \join_s, \delta_L)$ is a quadruple.
\end{lemma}
\begin{proof}
	If $\alg S \in \PHn$, then $\overline {\vv M}(\alg S)$ is a $\vv {MV}_n$ algebra and $\vv C(\alg S)$ is a cancellative hoop. Thus, it is only left to show that $\join_S$ is an external join. The proof of this last fact follows as the one in Lemma 4.11 in \cite{GiustariniManfucciUgolini25} since $\vv B(\alg S)$ is a maximal filter of $\vv B(\overline{\vv M}(\alg S))$. 
	\end{proof}

Thus, given $ \alg S \in \PHn$, $\alg Q(\alg S)=\overline{\vv M}(\alg S) \otimes_S^{\delta_L} \vv C(\alg S)$ is a $\PAn$ algebra. Let us call such construction {\em 	$\mathcal Q$-closure construction}.

Nicely, it can be shown that indeed $\alg S$ is a maximal filter for the resulting algebra.
\begin{lemma}
Let $\alg S \in \PHn$, then $S$ is a maximal filter for $\alg Q(\alg S)$.
\end{lemma}
\begin{proof}
Recall that given $x \in S$, $x=m(x)\meet c(x)$; thus one can define the map $f: \alg S \to \alg Q(\alg S)$ associating each $x \in S$ to the pair $[m(x), c(x)]$. It is not difficult to show that indeed $f$ defines an isomorphism between $\alg S$ and $\alg S (\alg S)$ which is the subalgebra of $\alg Q(\alg S)$ having as domain the set $$S(S)= \{ [m(x), c(x)] \ | \ m(x)\in \vv M(\alg S) \mbox{ and } c(x)\in \vv C(\alg S)\}.$$

Thus, it suffices to show that $\alg S(\alg S)$ is a maximal filter for $\alg Q(\alg S)$. Notice that by the isomorphism with $\alg S$, $\alg S(\alg S)$ is closed under product and $[1,1] \in \alg S(\alg S)$; thus it is left to check that it is upward closed. Suppose $[m(x), c(x)]\in \alg S(\alg S)$ and suppose that $[m(x), c(x)]\leq [m(y), c(y)]$; then we would like to show that $[m(y), c(y)] \in \alg S(\alg S)$. 

To help the reading, $b(m(x))=b $ and $b(m(y))=b'$.
Since $[m(x), c(x)]\leq [m(y), c(y)]$, then, by integrality, $$[m(x),c(x)]\Rightarrow [m(y), c(y)]=[m(x) \to m(y), h_{\neg b \join \neg b'} (c(x) \to c(y))]=[1,1]$$ which is equivalent to say that $m(x)\to m(y)=1$ and $h_{\neg b \join \neg b'}(c(x) \to c(y))=1$. Now from the first inequality, one gets that $m(x)\leq m(y)$ which implies that $m(y) \in \vv M(\alg S)$ since it is a maximal filter for $\overline { \vv M}(\alg S)$. Notice that if $m(x)\leq m(y)$, then $m(x)^{n}\leq m(y)^n$ getting that $b \leq b'$ and $b' \in \vv B(\vv M(\alg S))$ since it is a maximal filter for $\vv B(\overline {\vv M}(\alg S))$. Hence, $(\neg b\join \neg b') \not \in \vv B(\vv M(\alg S))$. Now, if $h_{\neg b \join \neg b'} (c(x) \to c(y))=1$, then, by integrality and (V1) in Definition \ref{def: definition of n-quadruples and external join}, $h_{\neg b \join \neg b'} (c(x)) \leq h_{\neg b \join \neg b'} (c(y))$ and since $h_{\neg b \join \neg b'}$ is order-preserving on $\alg C$ (by (V1) in Definition \ref{def: definition of n-quadruples and external join}), $c(x)\leq c(y)$.

So, since $\vv C(\alg S)$ is the radical of the algebra $\alg Q(\alg S)$, $c(y) \in \vv C( \alg S)$ and so the pair $[m(y), c(y)] \in \alg S(\alg S)$ as wished.

It is left to show that $\alg S(\alg S)$ is a maximal filter for $\alg Q(\alg S)$, i.e. it is not contained in any proper filter $F$ of $\alg Q(\alg S)$. Suppose that $[m(x), c(x)] \in \alg Q(\alg S)$, but not in $\alg S(\alg S)$. Then $m(x)\not \in \vv M(\alg S)$ as well as $b(m)=m^n$, getting that $b(m) \not \in \vv B(\vv M(\alg S))$. Hence, since $\vv M(\alg S)$ is a maximal filter for $\overline {\vv M}(\alg S)$ and $\vv B(\vv M(\alg S))$ is a maximal filter for $\vv B(\overline{\vv M}(\alg S))$, $\neg m \in \vv M(\alg S)$ and $\neg b(m)\in \vv B(\vv M(\alg S))$. Let then $F$ be a filter of $\alg Q(\alg S)$ containing $\alg S(\alg S)$ and such that $[m(x), c(x)]\in F$. Since $\neg m(x)\in \vv M(\alg S)$, then by definition $[\neg m(x), c(x)]\in \alg S(\alg S)$. Let $b=b(m(x))$ and $b'=b(\neg m(x))$; hence since $F$ is closed under product, $[m(x), c(x)]\odot [\neg m(x), c(x)] \in F$. Now, by definition of the product in $\alg Q(\alg S)$ 
\[
[m(x),c(x)]\odot [\neg m(x), c(x)]=[m(x) \cdot \neg m(x), h_{b \join \neg b'}(c)\meet h_{\neg b \join b'}(c \to c)\meet h_{\neg b \join \neg b'}(c^2)]=[0, h_{\neg b \join \neg b'}c^2]
\]
which is equal to $[0,1]$ since the first coordinates coincide and $$h_{\neg \nabla (0)}(h_{\neg b \join \neg b'}(c^2))=h_{\neg 0}(h_{\neg b \join \neg b'}(c^2))=1 \join_e h_{\neg b \join \neg b'}(c^2)=1=h_{\neg \nabla(0)}(1)$$. Hence, $F$ is not proper since $[0,1]$ is the bottom element for $\alg Q(\alg S)$, getting that $\alg S(\alg S)$ is a maximal filter. 
\end{proof}

Therefore, 

\begin{corollary}
$\PHn$-hoops coincide with the class of maximal filters of $\PAn$-algebras, seen as residuated lattices with the restricted operations.	
\end{corollary}

\subsection{Freeness of the construction}
In this section, we would like to show that the $\mathcal Q$-closure construction is indeed free, meaning that given $\alg H \in \PHn$, $\alg A \in \PAn$ and a hoop-morphism $h: \alg H \to \alg A$, we can extend it uniquely to a $\PAn$-homomorphism $\hat{h}: \alg Q(\alg H)\to \alg A$. Notice that if the construction if free in the above sense, if you start from a free algebra in $\PHn$ then what you get is exactly a free algebra in $\PAn$.

\begin{lemma}\label{freeconstr}
	Let $\alg H \in \PHn$, $\alg A \in \PAn$ and $h : \alg H \to \alg A $ a hoop-morphism; then there exists a unique extension of $h$ to a $\PAn$-morphism $\hat h: \alg Q(\alg H)\to \alg A$. Pictorially, 
\begin{center}
\begin{tikzpicture}
	\node (A) at (0,0) {$\alg H$};
	\node (B) at (2, 0) {$\alg Q (\alg H)$};
	\node (C) at (0, -2) {$\alg A$}; 
	\draw[->]  (A) -- (C);
	\draw[>->] (A) -- (B);
	\draw [->] (B) -- (C);
	\node[left] (D) at (0, -1) {$h$};
	\node[left] (E) at (1.6,-1 ) {$\hat h$};
\end{tikzpicture}
\end{center}
\end{lemma}
\begin{proof}
	Notice that a morphism between $\alg Q(\alg H)$ and $\alg A$ would be determined by a pair of good morphism $(f, g)$ where $f : \vv M(\alg Q(\alg H)) \to \vv M (\alg A)$, $g: \vv C(\alg Q(\alg H))\to \vv C(\alg A)$ and for any $b \in \vv B(\vv M(\alg Q (\alg H)))$ and $c \in \vv C(\alg Q(\alg H))$, 
	$$
	g(b \join_e c)=f(b) \join_e g(c).
	$$
	Notice that we don't ask any condition on the composition of the morphism with the rotation operator since in this case it is constantly equal to $1$. Moreover, recall that, by definition of $\mathcal Q$-closure, $\vv M(\alg Q(\alg H))= \mathcal {MV}(\vv M(\alg H))$ and $\vv C(\alg Q(\alg H))=\vv C(\alg H)$ and $\vv M(\alg Q(\alg H))=\vv M(\alg H)$.
	
	Consider $h: \alg H \to \alg A$, then one can consider the following two restrictions: 
	$$
	h: \vv M(\alg H)\to \vv M(\alg A) \qquad h: \vv C(\alg H) \to \vv C(\alg A).
	$$
	Thus, we can define $g$ to be exactly the restriction of $h$ to $\vv C(\alg H)$ while we define $f: \vv {M}(\overline{\vv M}(\alg H)) \to \vv M(\alg A)$ as
\begin{displaymath} f(a) =
\left\{
\begin{array}{l}
h(a) \mbox{ if } a \in \vv M(H)\\
\neg h(\neg a)\mbox { otherwise}
\end{array}
\right.
\end{displaymath}
Notice that $g$ is a homomorphism of cancellative hoops; thus we need to show that $f$ is a MV-morphism. It is worth noticing that the definition of $f$ corresponds to the one in \cite{ACV2010}; it follows from Lemma 3.4 in \cite{ACV2010} that $f$ is indeed an MV-morphism.

Hence, it is left to check that the pair $(f, g)$ satisfies the compatibility condition. If $b \in \vv B(\vv M(\alg H))$, then 
$$
g(b \join_e c)= g(b \join c)=h(b \join c)=h(b )\join h(c)=f(b)\join g(c)=f(b)\join g(c)
$$
while if $b \not \in  \vv B(\vv M(\alg H))$, 
$$
g(b \join_e c)=h(\neg b \to c)= h(\neg b) \to h(c)=\neg h(\neg b) \join h(c)= f(b) \join g(c)
$$
Thus, given $[m,c]\in \alg Q(\alg H)$, we can define $\hat h ([m, c])=f(m)\meet g(c)$. Notice that $\hat{h}$ extends uniquely $h$ since, by quadruple representation, $\hat{h}$ is uniquely determined by its restriction to the cancellative and MV-part. Moreover, the restriction to the MV-part is totally determined by its behavior on $\vv M(\alg H)$ since given an MV-element $m$, either $m \in \vv M(\alg H)$ or $\neg m \in \vv M(\alg H)$ since $\vv M(\alg H)$ is a maximal filter for $\vv M(\alg Q(\alg H))$.
\end{proof}

Let $\PAn$ be the algebraic category of $\PAn$-algebras and $\PHn$ the one of $\PHn$-hoops. We define the map $\Phi: \PHn \to \PAn$ in a way such that given $\alg A \in \PHn$, $$\Phi(\alg A)= \alg Q(\alg A)$$ and given $\alg A, \alg B \in \PHn$ and $h: \alg A \to \alg B$, $\Phi(h): \alg Q(\alg A) \to \alg Q(\alg B)$ is such that $$\Phi(h)([a, b])= [f(a), g(b)]$$ where $g$ is the restriction of $h$ to the radical of the algebra while $f: \vv M(\alg Q (\alg A)) \to \vv M(\alg Q (\alg B))$ is such that
\begin{displaymath} f(a) =
\left\{
\begin{array}{l}
h(a) \mbox{ if } a \in \vv M(A)\\
\neg h(\neg a)\mbox { otherwise}
\end{array}
\right.
\end{displaymath}

First of all, we would like to show that the maps defined above give a functor. 

\begin{lemma}\label{lemma: phi is a functor}
The map $\Phi$ is a functor.	
\end{lemma}
\begin{proof}
	Notice that the map is well-defined on the objects and morphisms since if $\alg A \in \PHn$, then $\alg Q(\alg A ) \in \PAn$ and by the previous lemma $\Phi (h)$ is a homomorphism of $\PAn$ algebras. 
	
	Thus, it is left to check that it preserves identities and compositions. First notice that $ \Phi(id)=(id, id)$ since the restriction of the identity map on the radical is still the identity map and if $b \not \in W(H)$, then $\Phi (id)(b)=\neg (id (\neg b))=\neg \neg b = b$. Let us now show that it preserves compositions. Consider $h: \alg A \to \alg B$ and $k: \alg B \to \alg C$ two $\PHn$-morphisms, 
	we would like to show that 
	$$
	\Phi(k \circ h)=\Phi(k)\circ \Phi(h)	$$
	The latter follows by the fact that $\Phi(k \circ h), \Phi(k)$ and $\Phi(h)$ are fully determined by their restrictions to $\alg A$, $\alg B$ and $\alg C$, that is by $h$ and $k$ themselves. 
	Thus, $\Phi$ is a functor.
\end{proof}
Lemma \ref{freeconstr} is telling us that the $\mathcal Q$-closure construction is free. To phrase it in categorical terms, we are able to exhibit the left adjoint to the {\em forgetful functor} $\Upsilon: \PAn \to \PHn$ that forgets the falsum constant $0$. Notice that via categorical arguments, it is known that such functor always exists, but there are no general techniques to exhibit the construction. 
We say that $\Phi$ is the left adjoint to $\Upsilon$ if there is a natural isomorphism $$\psi:\vv {hom}_{\PAn}(\Phi(-), -)\longrightarrow \vv {hom}_{\PHn}(-, \Upsilon(-)).$$ This means that for all objects $\alg A \in \vv \PHn$ and $\alg P \in \PAn$, $\psi$ gives a {\em natural} bijection between the morphism sets $\vv {hom}_{\PAn}(\Phi(\alg A), \alg P)\longrightarrow \vv {hom}_{\PHn}(\alg A, \Upsilon(\alg P))$, i.e. the following diagram commutes:
$$
\xymatrix{
{\rm hom}_{\PAn}(\Phi(\alg A_1), \alg P_1) \ar[r]^{\psi}\ar[d] & {\rm hom}_{\PHn}(\alg A_1, \Upsilon(\alg P_1)) \ar[d] \ar[l]\\
{\rm hom}_{\PAn}(\Phi(\alg A_2), \alg P_2) \ar[r]^{\psi} & {\rm hom}_{\PHn}(\alg A_2, \Upsilon(\alg P_2)) \ar[l]
}
$$
for all homomorphisms $h:\alg P_1 \longrightarrow \alg P_2$ and $k:\alg A_2 \longrightarrow \alg A_1$, where the vertical arrows are induced by composition.
In particular, given $\alg A \in \PHn, \alg P \in \PAn$, and 
$f: \Phi(\alg A)\longrightarrow  \alg P$, let $$\psi(f) = f_{\upharpoonright \alg A}.$$
The fact that $\psi$ is a bijection follows from Lemma \ref{freeconstr}, while the naturality condition can be checked by direct computation. The proof of the following theorem is standard.
\begin{theorem}\label{adj}
$\Phi$ is the free functor from $ \PHn$ to $ \PAn$.\end{theorem}

\section{Triple representation of $\PHn$-algebras}

In this section, we would like to move our focus on the class of varieties $\PHn$. In particular, we would like to provide a description of every algebra in a veriety $\vv V$ of $\PHn$, starting from its Wajsberg skeleton and radical. For the rest of the section, let us fix an $n \in \mathbb N$. 

Recall that given $x \in \alg A$ with $\alg A \in \PHn$, $x=m(x)\meet c(x)$ where $$m(x)=(x^n \to x^{n+1}) \to x \quad \mbox{ and } \quad c(x)=x^n \to x^{n+1}.$$
Moreover, 
$$
\vv M(A)=\{ x \in A \ | \ m(x)=x\} \qquad \vv C(A)= \{ x \in A \ | \ m(x)=1 \} \qquad \vv B(A)=\{x \in A \ | \ \nabla_n(x)=x \}
$$
are respectively the domains of the greatest $n$-Wajsberg, cancellative and generalized Boolean subalgebras of $\alg A$. Let us denote with $\vv M(\alg A)$, $\vv C(\alg A)$ and $\vv B(\alg A)$ such subalgebras. 
Notice also that $\vv B(A)\subseteq \vv M(A)$ and $\vv M(A) \cap \vv C(A)=\{1\}$.
\begin{proposition}
Let $\alg A \in \PAn^+$ and let $b \in \vv B(A)$, then $m(b)=b$ and $\vv B(\vv M(\alg A))=\vv B(\alg A)$.
\end{proposition}
As in the case of $\PAn$ algebras, the following holds:
\begin{lemma}\label{lemma: charact of boolean elements of MV-skeleton}
	Let $\alg A \in \PHn$; if $a \in \vv M( A)$, then $b(a)=a^n$ is the greatest Boolean element below $a$.
\end{lemma}
\begin{proof}
	The proof follows as the one of Lemma 4.2.8 in \cite{BusanicheMarcosUgolini19}.
\end{proof}
Moreover, it can be easily checked via the subdirect representation that the following properties hold when considering Boolean elements.
\begin{proposition}\label{prop: properties of boolean elements}
	Let $\alg A \in \PHn$ and let $a, a' \in \vv M(A)$; then $b(a)\ast b(a')=b(a \ast a')$ for $\ast \in \{ \cdot, \meet , \join \}$.
\end{proposition}

\subsection{The category of good triples and the functor $\Phi$}
As already seen before, it is not possible to uniquely construct an algebra in $\PAn$ starting from its MV-skeleton and radical (see for instance Theorem 3.3 \cite{MontagnaUgolini2015}). This suggests that to describe $\PHn$-algebras starting from their Wajsberg skeleton and radical, some additional structure is required. The idea is to introduce a third component, 
that will tell us how the boolean skeleton and the radical of the algebra interact. 
\begin{remark} Recall that the equivalence relation that enables one to define the universe of $\PAn$ algebra associated to a given $n$-quadruple, highly relies on the factor $\neg b \join c$ where $b$ is a Boolean element and $c$ a cancellative hoop element. Our intuition on the definition of the additional operator that links boolean and cancellative elements highly relies on the fact that in any BCIRL the term can be written positively since $\neg b \join c= b \to c$.
In particular, this suggests that in order to represent $\PHn$ hoops by means of triples, the right choice is an external implication. 
\end{remark} 
Thus, we are going to have a map, called {\em external implication} and denoted by $\to_e$, such that 
$$
\to_e: \vv B(A)\times \vv C(A)\to \vv C(A)
$$
satisfying suitable properties, that intuitively, make $\to_e$, to work exactly as the implication between elements of $\vv B(A)$ and $\vv C(A)$. Importantly, exactly these properties allow one to get a category equivalent to the algebraic category $\PHn$.

Notice that we do not need a quadruple representation since in this case the rotation operator is fixed to be exactly $\delta_L$, i.e. for any $x$ element of a $\PHn$-algebra, $\delta(x)=1$.
\begin{definition}\label{def: good triples}
A {\em good triple} is a triple $(\alg W, \alg C, \to_e)$ such that $\alg W$ is an $n$-Wajsberg hoop, $\alg C$ is a cancellative hoop such that $\alg W \cap \alg C=\{1\}$ and $\to_e: \vv B(W)\times C \to C$ such that: 
\begin{itemize}
\item[(E0)] for a fixed $b \in \vv B(W)$, let $h_b(x)=b \to_e x$. Then $h_b$ is an endomorphism of $\alg C$; 

\item[(E1)] $h_1(x)=x$ and $h_b(1)=1$;
\item[(E2)] $h_b(h_{b'}(x))=h_{b \cdot b'}(x)$;
\item[(E3)] $x \to h_b(y)=h_b(x \to y)$;
\item [(E4)] $h_{b \join b'}(x)=h_b(x)\meet h_{b'}(x)$;
\item [(E5)] $h_{b \meet b'}(x)=h_b(x)\join h_{b'}(x)$;
\item [(E6)] $h_b(x)\to y=(h_b(y)\to y )\meet h_b(x \to y)$.
\end{itemize}	
\end{definition}

Notice that from (E1) and (E3), it follows that 
$$
x \leq h_b(x)
$$
since $x \to h_b(x)=h_b(x \to x)=h_b(1)=1$. Moreover, from (E0) and (E3) it follows that $x \to h_b(y)=h_b(x)\to h_b(y)$.
\begin{lemma}
	Let $(\alg W, \alg C, \to_e)$ be a good triple and let $b, b' \in \vv B(W)$ and $x, y \in C$; then
	\begin{enumerate}
		\item if $b \leq b'$, then $h_{b'}(x)\leq h_b(x)$;
		\item if $x \leq y$, then $h_b(x)\leq h_b(y)$.
	\end{enumerate} 
\end{lemma}
\begin{proof}
	\begin{enumerate}
		\item Suppose that $b \leq b'$, then by (E4) in Definition \ref{def: good triples}, we have 
	\[
	h_{b'}(x)=h_{b \join b'}(x)=h_{b}(x)\meet h_{b'}(x)
	\]
	which implies that $h_{b'}(x)\leq h_b(x)$.
	\item Suppose $x \leq y$, then by (E0) and (E1) in  Definition \ref{def: good triples}, 
	\[
	h_b(x)\to h_b(y)=h_b(x\to y)=h_b(1)=1,
	\]
	which, by integrality, gives $h_b(x)\leq h_b(y)$.
	\end{enumerate}
\end{proof}


Consider $\alg A \in \PHn$; then we showed that $\vv M(\alg A)$ and $\vv C(\alg A)$ are respectively an $n$-Wajsberg hoop and a cancellative hoop; so
\begin{lemma}\label{lemma: good triple from an algebra}
	Let $\alg A \in \PHn$; then $(\vv M(\alg A), \vv C(\alg A), \to)$, where $\to$ is the restriction of the implication to $\vv B(A)\times \vv C(A)$ is a good triple.
\end{lemma}
\begin{proof}
	As already recalled, $\vv M(\alg A)$ and $\vv C(\alg A)$ are respectively an $n$-Wajsberg hoop and a cancellative hoop and $\vv M(\alg A)\cap \vv C(\alg A)=\{1\}$. Moreover, since $\to$ is the implication of $\alg A$, it is easy to check that it respects properties (E0)-(E6) using the subdirect representation.
\end{proof}
\begin{remark}
	Let $\mathbf A\in\PHn$, and suppose that $\mathbf A$ has a least element $0$. Then $0\in \vv B(\vv M(\mathbf A))$, and the external implication of the good triple $(\vv M(\alg A), \vv C(\alg A), \to)$ associated to $\alg A$ is such that
\[
0\to c=1
\]
for every $c\in \vv C(\mathbf A)$, since $\to$ is the restriction of the implication of $\mathbf A$.
In particular, this holds for the generating algebra $\alg \L_n\oplus\mathbf C_\omega$. 

Notice, however, that the existence of a least element $0_W$ in the Wajsberg component of an arbitrary good triple $(\alg W,\alg C,\to_e)$ does not necessarily imply that $0_W\to_e c=1$ for every $c\in C$.
\end{remark}

It immediately follows from the definition of good triple that given $(\alg W, \alg C, \to_e)$, for all $b \in \vv B(W)$, 
$$
\theta_b=\{(c, c') \ | \ c, c' \in C \mbox{ and } h_b(c)=h_b(c')\}
$$
is a congruence for $\alg C$ and $\theta_1$ is the minimum congruence. 

We are now ready to define the category that we are going to show to be equivalent to the one of $\PHn$. Adopting the terminology in \cite{UgoliniPhD}, 

\begin{definition}\label{def: good morphism pairs}
	A {\em good morphism pair} from a good triple $(\alg W, \alg C, \to_e)$ to another one $(\alg W', \alg C', \to_e')$ is a pair of maps $(f,g)$ such that $f$ is a homomorphism for the Wajsberg component, $g$ is a homomorphism for the cancellative hoop component and for any $b \in \vv B(W)$ and $c \in C$, the following compatibility condition holds: 
	$$g(b \to_e c)=f(b)\to_e' g(c).$$ 
\end{definition}
Notice that the composition between two good morphism pairs is defined componentwise. 
 Then, the {\em category of good triples}, denoted by $\mathcal T$, has as objects good triples and as morphisms the good morphism pairs.

Let $\Phi: \PHn \to \mathcal T$ be the map such that given $\alg A$ and $\alg B \in \PHn$ and $f: \alg A \to \alg B$, 
\begin{align*}
	&\Phi(\alg A)=(\vv M(\alg A), \vv C(\alg A), \to )\\
	&\Phi(f)=(f_{\upharpoonright_{\vv M(\alg A)} }, f_{\upharpoonright_{\vv C(\alg A)} })
\end{align*}
\begin{theorem}\label{thm: functor from PHn and T}
	The map $\Phi$ is a functor.
\end{theorem}
\begin{proof}
	Notice that $\Phi$ behaves well on the objects since given an algebra $\alg A \in 	\PHn$, then $\Phi(\alg A)$ is a good triple by Lemma \ref{lemma: good triple from an algebra}. Moreover given $f: \alg A \to \alg B$ a $\PHn$-morphism, than $f_{\upharpoonright_{\vv M(\alg A)}}: \vv M(\alg A) \to \vv M(\alg B)$ and $f_{\upharpoonright_{\vv C(\alg A)} }: \vv C(\alg A)\to \vv C(\alg B)$ and also notice they satisfy the compatibility condition since $f$ is a homomorphism and so it respects implications.
\end{proof}

\subsection{From good triples to algebras: how to invert the functor}
The aim of this section is to find the functor $\Psi: \mathcal T \to \PHn$ which is inverse to the functor $\Phi$ and the pair $(\Phi, \Psi)$ defines the desired categorical equivalence. The first step that we are going to take is to understand how to construct a $\PHn$-algebra $\alg A$ starting from a good triple $\alg T=(\alg W, \alg C, \to_e)$ in such a way that $\vv M(\alg A)$ is isomorphic to $\alg W$ and $\vv C(\alg A)$ is isomorphic to $\alg C$.

We can start from the observation that every element of an algebra $\alg A \in \PHn$ can be written as $x=w\cdot c$ where $w \in \vv M(A)$ and $c \in \vv C(A)$. Notice that in general such representation is not unique since, for instance, if one takes as $\alg A= \alg \L_n \oplus \alg C$, then, for any $x,y \in \vv C(A)\setminus \{1\}$ and $w \in  \vv M(A)\setminus \{1\}$, $w \cdot y= w \cdot x = w $. Therefore, in the next lemma, we would like to characterize all the $w, w' \in \vv M(A)$ and $c,c' \in \vv C(A)$ for which $w \cdot c= w' \cdot c'$. Notice that this is analogous to Lemma 4.2.16 in \cite{UgoliniPhD}. 
\begin{lemma}\label{lemma: ordering in the construction}
	Let $\alg A \in \PHn$ and let $w \in \vv M(A)$ and $c, c' \in \vv C(A)$; then the following are equivalent: 
	\begin{enumerate}
		\item $w \cdot c= w \cdot c'$;
		\item $b(w)\cdot c= b(w)\cdot c'$;
		\item $b(w)\to c= b(w)\to c'$.
	\end{enumerate}
\end{lemma}
\begin{proof}
By Birkhoff's subdirect representation theorem and the fact that quasiequations are preserved under subalgebras and direct products, in order to check the validity of a quasiequation in a variety it suffices to check it in its subdirectly irreducible members. Moreover, since by Theorem 7.9 (e) and (f) in \cite{AglianoMontagna03} the subdirectly irreducible members of $\PHn$ are either of the form $\alg \L_k \oplus \alg C_\omega$ with $k$ dividing $n$ or $\alg C_\omega$, they are all subalgebra of $\alg \L_n \oplus \alg C_\omega$. Therefore, it suffices to check the validity of quasiequations in $\alg \L_n \oplus \alg C_\omega$. We will use this result in the rest of the proof.

	To show that (1) implies (2), notice that if $w \cdot c=w \cdot c'$, then 
	$$
	w^n \cdot c= w^{n-1} \cdot w \cdot c = w^{n-1}\cdot w \cdot c'=w^n \cdot c'.
	$$
	For the vice versa, suppose that $b(w)\cdot c= b(w)\cdot c'$. In $\alg \L_n \oplus \alg C_\omega$, the only Boolean elements are $0$ or $1$ and also notice that $b(w)=1$ iff $w=1$. Hence, if $b(w)=1$, then $w \cdot c = w \cdot c'$ while if $b(w)=0$, then, by definition of $b(w)$, $w < 1 $ and in this case, by definition of the operations, $w \cdot c=w= w \cdot c'$ getting the thesis. 
	
	Let us now check that (2) is equivalent to (3). From left to right, in $\alg \L_n \oplus \alg C_\omega $, $b(w)=1$ or $b(w)=0$. If $b(w)=1$, then $c=c'$ and $b(w)\to c=1 \to c= c= c'=1 \to c'=b(w)\to c'$; if $b(w)=0$, then $0 \to c= 1 = 0 \to c'$ and so $b(w)\to c=b(w)\to c'$.
For the converse, suppose that $b(w) \to c = b(w) \to c'$; in $\alg L_n \oplus \alg C_\omega$, if $b(w)=1$, then, form the hypothesis, $c=c'$ getting that $b(w)\cdot c=1 \cdot c=c =c'=1 \cdot c'=b(w)\cdot c'$ while if $b(w)=0$, then $b(w)\cdot c=b(w)\cdot c' =0$. Hence, the claim is settled.
%
%
\end{proof}
The above lemma suggests that given a good triple $(\alg W, \alg C, \to_e)$, one can define the following relation on $W \times C$:

$$
(w, c)\preceq (w', c') \mbox{ iff } w \leq w' \mbox{ and } h_{b(w)}(c)\leq h_{b(w)}(c').
$$
\begin{lemma} \label{lemma: preordering }
	Let $(\alg W, \alg C, \to_e)$ be a good triple; then $\preceq$ is a preorder on $W \times C$. 
\end{lemma}
\begin{proof}
	Reflexivity easily follows, so it is left to show that the above relation is transitive. Hence, suppose that $(w, c)\preceq (w',c')$ and $(w',c')\preceq (w'', c'')$; then $w \leq w' \leq w''$. Moreover, 
	\begin{equation*}
		h_{b(w)}(h_{b(w')}(c'))=h_{b(w)\meet b(w')}(c')=h_{b(w)}(c')
	\end{equation*}
	\begin{equation*}
		h_{b(w)}(h_{b(w')}(c''))=h_{b(w)\meet b(w')}(c'')=h_{b(w)}(c'')
	\end{equation*}
where the third equality in both equations follows from the fact that since $w \leq w'$, then $b(w)\leq b(w')$, by Lemma \ref{lemma: charact of boolean elements of MV-skeleton} and the ordering on $\alg W$. Notice that by monotonicity of the external implication, $h_{b(w)}(c')\leq h_{b(w)}(c'')$ and so 
$$
h_{b(w)}(c)\leq h_{b(w)}(c')\leq h_{b(w)}(c'')
$$
getting $(w, c)\preceq (w'', c'')$ as wished. 
\end{proof}

Consider the good triple $(\alg W, \alg C, \to_e)$; then one can define an equivalence relation on $W \times C$ as follows: 
$$
(w, c)\sim (w',c') \mbox{ iff } w=w' \mbox{ and } h_{b(w)}(c)=h_{b(w)}(c').
$$
Indeed, it can be easily seen that $(w, c)\sim (w',c')$ iff $(w, c) \preceq (w',c')$ and $(w',c')\preceq (w,c)$ and so reflexivity, transitivity and symmetry follow from the definition of the preorder $\preceq$. 

Hence, consider $W \times C/ \sim$ and denote by $[w, c]$ the equivalence class of $(w,c)$ via $\sim$, then it immediately follows from Lemma \ref{lemma: preordering } that the relation 
$$
[w, c] \triangleleft [w',c'] \mbox{ iff } (w, c)\preceq (w',c')
$$
is a well-defined partial order on $W \times C/\sim$.

\begin{remark}
	Notice that the above defined equivalence relation corresponds to the one defined in \cite{MontagnaUgolini2015}, where we identify the term $\neg b(w)\join_e c$ with $b(w)\to_e c$. Observe that this identification makes sense since the external implication should represent the implication between Boolean and cancellative elements and in $\PAn$ algebras $\neg b \join c = b \to c$ where $b$ is a Boolean element and $c$ a cancellative one.	Notice also that with this identification, some of the results in \cite{BusanicheMarcosUgolini19} can be proven to be true also in this framework and the proofs will have a similar structure of the corresponding ones in \cite{BusanicheMarcosUgolini19, UgoliniPhD}. 
\end{remark}

Now we have all the ingredients to construct the algebra associated to a given good triple. 

\begin{definition}\label{def: the algebra from a good triple}
	Let $(\alg W, \alg C, \to_e)$ be a good triple; then $\alg W \otimes_e \alg C$ is the algebra having as domain $W \times C / \sim $, as monoidal unit $[1,1]$ and as operations: 
	\begin{align*}
		& [w, c] \odot [w',c']= [w \cdot w', h_{b(w \cdot w')}(c \cdot c') \meet h_{b(w)\to b(w')}(c' \to c)\meet h_{b(w')\to b(w)}(c \to c')]\\
		&[w, c] \Rightarrow [w',c']=[w \to w', h_{b(w \cdot w')}(c \to c')]
	\end{align*}
\end{definition}
The next goal is to show that the algebra obtained above is indeed a $\PHn$-algebra. First of all, we would like to show that the above operations are well-defined. 

\begin{lemma}\label{lemma: well def operation }
	The operations in $\alg W \otimes_e \alg C$ are well-defined. 
\end{lemma}
\begin{proof}
	Suppose that $(w, c) \sim (w', c')$; then one needs to check that the following holds: 
	\begin{enumerate}
		\item $[w, c]\odot [w'', c''] = [w', c']\odot [w'', c'']$
		\item $[w, c]\Rightarrow [w'', c''] = [w', c']\Rightarrow [w'', c'']$
		\item $[w'', c'']\Rightarrow [w, c] = [w'', c'']\Rightarrow [w', c']$
	\end{enumerate}
	Recall that $(w, c) \sim (w', c')$ iff $w=w'$ and $h_{b(w)}(c)=h_{b(w)}(c')$. To help the reading, in what follows let us denote with $b, b'$ and $b''$ the terms $b(w), b(w')$ and $b(w'')$ respectively. Moreover, recall that $b(x \cdot y)=b(x)\cdot b(y)$, $b(w \cdot w'')=bb''$ and $b(w' \cdot w'')=b'b''$.
	
	Let us start proving (1). By definition of the product, 
	\begin{align*}
		[w, c]\odot [w'', c'']=[w \cdot w'', h_{bb''}(c \cdot c'') \meet h_{b\to b''}(c'' \to c)\meet h_{b''\to b}(c \to c'')]
	\end{align*}
	 and 
	\begin{align*}
		[w', c']\odot [w'', c'']=[w' \cdot w'', h_{b'b''}(c' \cdot c'') \meet h_{b'\to b''}(c'' \to c')\meet h_{b''\to b'}(c '\to c'')].
	\end{align*}
	Now, since $w=w'$, $w \cdot w''= w' \cdot w''$, so one only needs to check that $h_{bb''}(A)=h_{bb''}(B)$ where $A$ is the cancellative component of the first product and $B$ the one of the second product. By property (E0) of Definition \ref{def: good triples}, $h_{bb''}$ distributes over meets, so it suffices to check that, once a suitable distribution is performed, the corresponding meetands coincide. 
	Thus, let us first show that 
	$$
	h_{bb''}(h_{bb''}(c \cdot c''))=h_{bb''}(h_{b '\cdot b''}(c' \cdot c'')).
	$$
	To do so, we will show a stronger equality, i.e. $h_{bb''}(c \cdot c'')=h_{b'b''}(c' \cdot c'')$. Indeed
	\begin{align*}
		h_{bb''}(c \cdot c'') &= h_{b''}(h_{b}(c \cdot c''))\\
		&=h_{b''}(h_{b}(c)\cdot h_{b}(c''))\\
		&=h_{b''}(h_{b'}(c') \cdot h_{b'}(c''))\\
		&=h_{b''}(h_{b'}(c' \cdot c''))\\
		&=h_{b''b'}(c' \cdot c'')
	\end{align*}
where the first and the fifth equalities follow from (E2) in Definition \ref{def: good triples}, the second and the fourth ones from property (E0) in Definition \ref{def: good triples}, the third one from the fact that $(w,c)\sim (w',c')$ and the last one from Proposition \ref{prop: properties of boolean elements} and idempotency of the Boolean elements.

Let us now check that 

\begin{align*}
h_{bb''}\bigl(h_{b\to b''}(c''\to c)\meet h_{b''\to b}(c\to c'')\bigr)=h_{b\cdot b''}\bigl(h_{b'\to b''}(c''\to c')\meet h_{b''\to b'}(c'\to c'')\bigr).
\end{align*}
Thus,
\begin{align*}
	h_{bb''}(h_{b \to b''}(c'' \to c)\meet h_{b'' \to b}(c \to c'')) &= h_{bb''}(h_{b \to b''}(c'' \to c))\meet h_{bb''}(h_{b'' \to b}(c \to c''))\\
	&=h_{bb''(b \to b'')}(c'' \to c) \meet h_{bb''(b'' \to b)}(c \to c'')\\
	&=h_{b \meet b''}(c'' \to c)\meet h_{b \meet b''}(c \to c'')\\
	&=h_{b''}(h_b(c'')\to h_b(c))\meet h_{b''}(h_b(c) \to h_b(c''))\\
	&=h_{b''}(h_{b'}(c'')\to h_{b'}(c'))\meet h_{b''}(h_{b'}(c')\to h_{b'}(c''))\\
	&=h_{b'' \meet b'}(c'' \to c')\meet h_{b'' \meet b'}(c' \to c'')\\
	&=h_{b'b''(b' \to b'')}(c'' \to c') \meet h_{b'b''(b'' \to b')}(c' \to c'')\\
	&= h_{b'b''}(h_{b' \to b''}(c'' \to c')) \meet h_{b'' \to b'}(c' \to c'')
\end{align*}
where the first equality follows from property (E0) in Definition \ref{def: good triples}, the second one and the last one by property (E2) in Definition \ref{def: good triples}, the third one and the seventh one by the fact that in hoops $x(x \to y)=x \meet y$, the fourth and the sixth by properties (E0) and (E2) in Definition \ref{def: good triples}, the fifth by the fact that $(w,c)\sim (w',c')$. Hence, $[w, c ] \odot [w'',c''] \sim [w',c']\odot [w'', c'']$. 

Let us now check that (2) holds. By definition of the operations 
\begin{align*}
	[w, c]\Rightarrow [w'',c'']=[w \to w'', h_{bb''}(c \to c'')]
\end{align*}
and 
\begin{align*}
	[w', c']\Rightarrow [w'',c'']=[w' \to w'', h_{b'b''}(c' \to c'')].
\end{align*}
Again, since $w=w'$, $w \to w''=w' \to w''$; hence it is left to check that 
$$
h_{b\to b''}(h_{bb''}(c \to c''))= h_{b\to b''}(h_{b'b''}(c' \to c''))
$$
Thus, 
\begin{align*}
h_{b\to b''}(h_{bb''}(c \to c'')) &= h_{(b\to b'')bb''}(c \to c'')\\
&=h_{b\meet b''}(c \to c'')\\
&=h_{b''}(h_{b}(c \to c''))\\
&=h_{b''}(h_{b}(c)\to h_{b}(c''))\\
&=h_{b''}(h_{b'}(c')\to h_{b'}(c''))\\
&=h_{b''}(h_{b'}(c' \to c''))\\
&=h_{b'\meet b''}(c' \to c'')\\
&=h_{(b'\to b'')b'b''}(c' \to c'')\\
&=h_{b'\to b''}(h_{b'b''}(c' \to c''))
\end{align*}
where the first equality follows from property (E2) in Definition \ref{def: good triples}, the second one as well as the seventh one from the fact that in hoops $x(x \to y)=x \meet y$, the third one, the sixth one and the last one  from property (E2) in \ref{def: good triples}, the fourth one from property (E0) in \ref{def: good triples}, the fifth one from the fact that $(w,c)\sim (w',c')$. Hence, $[w, c]\Rightarrow [w'', c''] \sim [w',c'] \Rightarrow [w'', c'']$. 

Lastly, to check point (3), one can use a similar strategy to the one applied to show the validity of point (2). Thus, the operations are well-defined.
\end{proof}
To show that it is indeed an algebra in $\PHn$, we first need some technical results. 

Consider an $n$-Wajsberg hoop $\alg W$ and take its MV-closure $\mathcal {MV}(\alg W)$. Let $p $ be a maximal filter of the Boolean skeleton of $\mathcal {MV}(\alg W)$, i.e.\ $ p \in \vv{Max}(\vv B(\mathcal {MV}( W)))$. Let $\langle  p \rangle$ be the filter in $\mathcal {MV}(\alg W)$ generated by $ p$ and take the quotient $\mathcal {MV}(\alg W)/{\langle  p \rangle}$. Recalling that the elements of the MV-closure construction coming from the starting algebra are all of the form $(x, 1)$, we can consider the set 
$$
W/\langle p \rangle =\{ [(x,1)] \ | \ [(x, 1)] \in \mathcal{MV}(W)/\langle p \rangle \}
$$
\begin{definition}
	Let $\alg W$ be an $n$-Wajsberg hoop; then we define $\alg W/ \langle p \rangle$ to be the algebra having as domain the set $W/\langle p \rangle$ and as operations the ones of $\mathcal {MV}(\alg W)/\langle p \rangle$ restricted to $W / \langle p \rangle$.
\end{definition}

\begin{remark} In what follows we will consider the trivial algebra subdirectly irreducible. Notice that this will not cause any problem since in hoops we just have the constant $1$. This stylistic choice follows from the fact that $\alg W/{\langle p \rangle}$ results to be trivial whenever $p=\vv B(\alg W)$. Indeed, in this precise case $\langle p \rangle = W$ which is a maximal filter for $\mathcal {MV}(\alg W)$. From now on, let us denote with $\alg \L_0^+$ the trivial algebra.
\end{remark}

\begin{lemma}\label{lemma: wajesberg components of the w.b.p.}
	Let $\alg W$ be an $n$-Wajsberg hoop and let $p \in \vv{Max}(\vv B(\mathcal {MV}(\alg W)))$. Given that $\langle p \rangle$ is the filter in $\mathcal {MV}(\alg W)$ generated by $p$, then $\alg W/ \langle p \rangle $ is a subdirectly irreducible algebra in $\vv V(\alg \L_n^+)$. Moreover, $\alg W$ is a subdirect product of the family $\{\alg W/ \langle p \rangle \}_{p \in \vv{Max}(\vv B(\mathcal {MV}(\alg W)))}$.
\end{lemma}
\begin{proof}
First of all, notice that in case $ p = \vv B(W)$, then the algebra $W/\langle p \rangle $ is trivial, and so subdirectly irreducible. 

Thus, consider $p  \neq \vv B(W)$. First observe that the operations in $\alg W/ \langle p \rangle $ are well-defined since the ones in $\mathcal {MV}(\alg W)/\langle p \rangle$ are defined coordinate wise. Moreover, since $\mathcal {MV}(\alg W)/\langle p \rangle$ is an algebra in $\vv V(\alg \L_n)$ and $\alg W/ \langle p \rangle$ is its $0$-free subreduct, it belongs to $\vv V(\alg \L_n^+)$.

Consider $\mathcal {MV}(\alg W)/\langle p \rangle$; then it is a subdirectly irreducible MV-algebra in $\vv V(\alg \L_n)$, i.e.\ it is of the form $\alg \L_k$ for some $k$ dividing $n$ (see Theorem 6.3.2 \cite{CDM}). Thus, since $W/\langle p \rangle$ is a $0$-free subreduct of $\mathcal {MV}(\alg W)/\langle p \rangle$, it is isomorphic to an algebra $\alg \L_{z}^+$ with $z$ dividing $k$ which divides $n$. Hence, it is a subdirectly irreducible algebra in $\vv V(\alg \L_{n}^+)$.

To prove that $\alg W \preceq \prod_{p \in \vv{Max}(\vv B(\mathcal {MV}(\alg W)))} \alg W /\langle p \rangle $, it suffice to check that $\bigcap_{p \in \vv{Max}(\vv B(\mathcal {MV}(\alg W)))} \langle p \rangle = \{1\}$ since the claim will follows by Birkhoff's theorem. Suppose that $x \in \bigcap_{p \in \vv{Max}(\vv B(\mathcal {MV}(\alg W)))} \langle p \rangle$, then $x \in \langle p \rangle$ for any $p \in \vv{Max}(\vv B(\mathcal {MV}(\alg W)))$. Recalling that $x^n$ is the greatest Boolean element below $x$, $x^n \in p$ for any $p \in \vv{Max}(\vv B(\mathcal {MV}(\alg W)))$. Since $\bigcap_{p \in \vv{Max}(\vv B(\mathcal {MV}(\alg W)))} p = \{1\}$, $x^n=1$ getting that $x=1$. Therefore, the claim follows.
\end{proof}

\begin{notation}
	From now on, since the Wajsberg hoop $\alg W$ is isomorphic to the subalgebra $\mathcal {MV}(\alg W)$ having as domain the set of pairs of the form $(x,1)$, we will identify any such pairs with its first coordinate. 
\end{notation}

In what follows, consider $(\alg W, \alg C, \to_e)$ to be a good triple.

Let $p \in \Max(\vv B(\mathcal {MV}(\alg W)))$; the idea is to define a map $H_b: \alg C \to \alg C$ that intuitively represents the extension of the external implications to the elements that have been added by the MV-closure construction. Hence, if $b \in \vv B(W)$, then we want $H_b$ to coincide with the external implication of the given good triple. If instead $b \not \in \vv B(W)$, then, since $\vv B(\alg W)$ is a maximal filter for $\vv B(\mathcal {MV}(\alg W))$, there is an element $d \in \vv B(W)$ such that $\neg d=b$ and we would define $H_b(x)=H_{\neg d}(x)=(d \to_e x)\to x$, since it mimics the property of boolean elements in $\PAn$-algebras for which if $b$ is a Boolean element and $c$ a radical element, then $\neg b \to c = b \join c=(b \to c)\to c$. 

Hence, for any $b \in p$, $H_b: C \to C$ is such that 
\[
H_b(x)=\begin{cases}
 h_b(x) & \text{if }b\in B(W),\\
 (h_{\neg b}(x))\to x & \text{if }b\notin B(W).
\end{cases}
\]

\begin{lemma}\label{lemma: kerHb is a congruence}
	Let $p \in \Max(\vv B(\mathcal {MV}(\alg W)))$; then for any $b \in p$, $H_b: C\to C$ is an endomorphism of $\alg C$.
\end{lemma}

\begin{proof}To prove the claim, one needs to show that $H_b(x \ast y)=H_b(x)\ast H_b(y)$, where $\ast \in \{ \cdot, \to \}$. If $b\in \vv B(W)$, the claim follows from (E0) in Definition \ref{def: good triples}. Let then $b\notin \vv B(W)$ and consider $x,y\in C$.
Since $b\notin \vv B(W)$ and $\vv B(W)$ is a maximal filter for $\vv B(\mathcal {MV}(\alg W))$, there exists a $d\in B(W)$ such that $b=\neg d$; hence
\begin{align*}
H_b(xy)
 &=h_d(xy)\to xy\\
 &=\bigl((y\to h_d(xy))\to x\bigr)(h_d(xy)\to y)\\
 &=\bigl(h_d(y\to xy)\to x\bigr)(h_d(xy)\to y)\\
 &=\bigl(h_d(x)\to x\bigr)(h_d(xy)\to y)\\
 &=\bigl(h_d(x)\to x\bigr)
 \bigl((h_d(y)\to y)\wedge h_d(xy\to y)\bigr)\\
 &=H_b(x)H_b(y).
\end{align*}
 where the second equality follows from the fact that cancellative hoops satisfy $x \to yz=((x \to z)\to y)(x \to z)$, the third from (E3) in Definition \ref{def: good triples}, the fourth from cancellativity, the fifth from (E6) in Definition \ref{def: good triples} and the last one from the definition of $H_b$ and the fact that $h_d(xy \to y)=1$ (by (E1) in Definition \ref{def: good triples} and the fact that $xy \leq y$). 
 
It is left to show that 
$$H_b(x\to y)=H_b(x)\to H_b(y).$$
From now on, to help the reading, let $k_d(x)=h_d(x)\to x$.
Observe that since $x(x \to y)=x \meet y$, if one manages to show that $k_d(x \meet y)=k_d(x)\meet k_d(y)$, we would get $k_d(x)(k_d(x)\to k_d(y))=k_d(x)(k_d(x \to y))$, and so, by cancellativity, $k_d(x \to y)=k_d(x)\to k_d(y)$.

 Notice that if $x \leq y$, then $h_d(x)\to x \leq h_d(x)\to y=(h_d(y)\to y)\meet (h_d(x \to y))=h_d(y)\to y$, where the first equality follows from (E6) in Definition \ref{def: good triples} and the last one from (E1) again in Definition \ref{def: good triples}, getting that $k_d(x)\leq k_d(y)$. Hence, since $x\meet y \leq x$ and $x \meet y \leq y$, $k_d(x \meet y)\leq k_d(x)$ and $k_d(x \meet y)\leq k_d(y)$, getting $k_d(x \meet y)\leq k_d(x)\meet k_d(y)$.

Moreover since $x=h_d(x)\meet x=h_d(x)(h_d(x)\to x)=h_d(x)k_d(x)$, we have that
\begin{align*}
h_d(x\wedge y)(k_d(x)\wedge k_d(y))&\le h_d(x)k_d(x)=x,\\
h_d(x\wedge y)(k_d(x)\wedge k_d(y))&\le h_d(y)k_d(y)=y.
\end{align*}

So $h_d(x\wedge y)(k_d(x)\wedge k_d(y))\le x\wedge y$ and by residuation
\[
k_d(x)\wedge k_d(y)\le h_d(x\wedge y)\to(x\wedge y)=k_d(x\wedge y).
\]
getting the thesis. 
Hence $H_b$ is a homomorphism for any $b\in p$.
\end{proof}

Define now
\[
\Theta_p=\{(c,c')\in C\times C\mid\exists b\in p:\ H_b(c)=H_b(c')\}.
\]
We would like to show that $\Theta_p$ is a congruence for any $p \in \Max(\vv B(\mathcal {MV}(\alg W)))$ and that $\alg C$ can be written as a subdirect product of the family $\{C/{\Theta_p}\}_{p \in \Max(\vv B(\mathcal {MV}(\alg W)))}$. To do so, we first need some technical lemmas. 
\begin{lemma}\label{lemma: reverse ordering for Hb}
Let $b,b'\in B(\mathcal {MV}(\alg W))$; if $b\le b'$, then $H_{b'}(x)\le H_b(x)$.	
\end{lemma}
\begin{proof}
Notice that if $b, b' \in \vv B(W)$ the claim follows from (E4). 

If $b, b' \not \in \vv B(W)$, then, since $\vv B(\alg W)$ is a maximal filter of $\vv B(\mathcal {MV}(\alg W))$, there exists $d, d' \in \vv B(W)$ such that $b=\neg d, b'=\neg d'$ and $d' \leq d$. By (E4) in Definition \ref{def: good triples}, $h_d(x)\leq h_{d'}(x)$ and so $h_d(x)\to x \geq h_{d'}(x)\to x$ getting that $H_b(x)=h_d(x)\to x \geq h_{d'}(x)\to x =H_{b'}(x)$.

If $b'\in \vv B(W)$ and $b\notin \vv B(W)$, then again by maximality of $\vv B(\alg W)$, $b=\neg d$ for some $d \in \vv B(W)$. Since $b \leq b'$, $1=b \to b'=\neg b \join b'=d \join b'$ which implies that $h_d(x)\meet h_{b'}(x)=h_{b' \join d}(x)=h_1(x)=x$. Hence, since $h_{b'}(x)\cdot h_d(x)\leq h_{b'}(x)\meet h_d(x)=x$, by residuation $h_{b'}(x)\leq h_d(x)\to x$ giving $H_{b'}(x)=h_{b'}(x)\leq h_d(x)\to x=H_b(x)$ as wished.

Notice that these are all the cases one needs to consider since if $b' \notin \vv B(W)$ and $b \in \vv B(W)$, by definition of the ordering for the MV-closure construction, either $b' \leq b$ or they are incomparable.
\end{proof}

Moreover, 
\begin{lemma}\label{lemma: join becomes meet in Hb}
	Let $p \in \Max{\vv B(\mathcal {MV}(\alg W))}$ and let $b, b' \in p$; then $H_{b \join b'}(x)=H_b(x)\meet H_{b'}(x)$ for any $x \in \alg C$.
\end{lemma}
\begin{proof}
To prove the claim, one needs to consider different cases. If $b , b' \in \vv B(\alg W)$, then since it is a filter for $\vv B(\mathcal {MV}(\alg W))$, $b \join b' \in \vv B(\alg W)$ and so since $H_{b \join b'}(x)=h_{b\join b'}(x)$, $H_b(x)=h_b(x)$ and $H_{b'}(x)=h_{b'}(x)$, the claim follows from (E4) in Definition \ref{def: good triples}. 

If $b,b'\notin\vv B(W)$, then, by maximality of $\vv B(\alg W)$, there exist $d, d ' \in \vv B(W)$ such that $b=\neg d$ and $b'=\neg d'$ and so $b\vee b'=\neg d\vee\neg d'=\neg(d\wedge d')$.
So
\begin{align*}
H_{b\vee b'}(x)&=h_{d\wedge d'}(x)\to x\\
&=(h_d(x)\vee h_{d'}(x))\to x\\
&=(h_d(x)\to x)\wedge(h_{d'}(x)\to x)
 =H_b(x)\wedge H_{b'}(x),
\end{align*}
where the second equality follows from (E5).

If $b\in \vv B(W)$ e $b'\notin \vv B(W)$, then again by maximality of $\vv B(\alg W)$, $b'=\neg d$ for some $d\in \vv B(W)$.

Notice that $b\vee b'=b\vee\neg d=d\to b$ and $d\to b\in \vv B(W)$ since $b \leq d \to b$ and $\vv B(\alg W)$ is a filter. In order to show that $H_{b\join b'}(x)=H_b(x)\meet H_{b'}(x)$, we first need to prove some identities that will be useful later. Notice first that $H_{b \join b'}(x)=H_{\neg d \join b}(x)=H_{d \to b}(x)=h_{d\to b}(x)$ since $d \to b \in \vv B(W)$. Hence, what we need to prove is that $H_{d \to b}(x)=H_{b}(x)\meet H_{b'}(x)$.

To help the reading, let
\[
k_d=h_d(x)\to x.
\]
Observe that $x=h_d(x)k_d(x)$ since $x\le h_d(x)$ and $h_d(x)k_d(x)=h_d(x)(h_d(x)\to x)=h_d(x)\wedge x$ by the fact that in hoops $x(x \to y)=x \meet y$.

Moreover, from (E5) in Definition \ref{def: good triples} and the fact that in a Boolean algebra $d \join (d \to b)=1$, 
\[
h_{d\to b}(x)\wedge h_d(x)=h_{d\vee(d\to b)}(x)=h_1(x)=x
\]
and, by (E4) and (E5) in Definition \ref{def: good triples} and the fact that in a Boolean algebra $x\meet (x \to y)=x \meet y$, we also have that
\[
h_{d\to b}(x)\vee h_d(x)=h_{(d\to b)\meet d}(x)=h_d(x)\vee h_b(x).
\]
Moreover, it can be shown that $h_d(x)\vee k_d(x)=1$.

Indeed, first notice that 
\begin{align*}
k_d(x)\to h_d(x)
 &=h_d(k_d(x)\to x)\\
 &=h_d(k_d(x)\to k_d(x)h_d(x))\\
 &=h_d(h_d(x))\\
 &=h_d(x).
\end{align*}
Then, by the fact that in cancellative hoops $x \join y = (x \to y )\to y$,
\begin{align*}
k_d(x)\vee h_d(x)
 &=(k_d(x)\to h_d(x))\to h_d(x)\\
 &=h_d(x)\to h_d(x)=1.
\end{align*}
Hence, making use of the above identities and the fact that $(C, \meet, \join)$ with $x \join y = (x \to y)\to y$ and $x \meet y=x(x \to y)$ is a distributive lattice, 
\begin{align*}
h_{d\to b}(x)
 &=h_{d\to b}(x)\wedge(k_d(x)\vee h_d(x))\\
 &=(h_{d\to b}(x)\wedge k_d(x))\vee(h_{d\to b}(x)\wedge h_d(x))\\
 &=(h_{d\to b}(x)\wedge k_d(x))\vee x\\
 &=(h_{d\to b}(x)\wedge k_d(x))\vee(h_d(x)\wedge k_d(x))\\
 &=k_d(x)\wedge(h_{d\to b}(x)\vee h_d(x))\\
 &=k_d(x)\wedge(h_d(x)\vee h_b(x))\\
 &=(k_d(x)\wedge h_d(x))\vee(k_d(x)\wedge h_b(x))\\
 &=x\vee(k_d(x)\wedge h_b(x))=k_d(x)\wedge h_b(x).
\end{align*}

Hence $H_{b\vee b'}(x)=H_{\neg d \join b}=H_{d \to b}=h_{d \to b}(x)=(h_d(x)\to x) \land h_b(x)=H_b(x)\wedge H_{b'}(x)$.

The case in which $b\notin \vv B(W)$ e $b'\in \vv B(W)$ can be treated with a similar argument. 

\end{proof}
 We are then ready to show that $\Theta_p$ is a congruence for $\alg C$ for any maximal Boolean filter of $\mathcal {MV}(\alg W)$.
\begin{theorem}\label{thm: theta p is a congruence}
 $\Theta_p$ is a congruence of $\alg C$ for any $p \in \Max(\vv B(\mathcal {MV}(\alg W)))$.
 \end{theorem}

\begin{proof}
	
 Notice that, by definition of $\ker (H_b)$, $\Theta_p=\displaystyle\bigcup_{b\in p}(\ker (H_b))$. Moreover, for any $b \in p$, $\ker(H_b)$ is a congruence of $\alg C$ by Lemma \ref{lemma: kerHb is a congruence}. Let us denote by $\Theta_b$ the kernel of $H_b$.

Hence, in order to show that $\Theta_p=\bigcup_{b\in p}\Theta_b$ is a congruence for $\alg C$, it suffices to show that $C_p=\{\Theta_b\}_{b\in p}$ is a directed family of congruences.

First of all, notice that $ C_p$ is non-empty. Indeed, since $p$ is a filter, $1\in p\Rightarrow\Theta_1\in\mathcal C_p$.

Thus it is left to show that for any $\Theta_b,\Theta_{b'}\in  C_p$, there exists $\Theta_{b''}\in C_p$ such that $\Theta_b\subseteq\Theta_{b''}$ and $\Theta_{b'}\subseteq\Theta_{b''}$.

Observe first that by Lemma \ref{lemma: reverse ordering for Hb}, if $b, b' \in p$ and $b \leq b'$, then $\Theta_{b'}\subseteq \Theta_b$. Indeed if $(c,1) \in \Theta_{b'}$, then
$H_{b'}(c)=H_{b'}(1)=1$ getting $H_b(c)\geq H_{b'}(c)=1$ and so $H_b(c)=1$ which implies that $(c,1)\in  \Theta_b$.

%
%
%
%

Hence let $\Theta_b,\Theta_{b'}\in C_p$ and consider $b\wedge b'$. Since $p$ is a maximal filter, $b\wedge b'\in p$ and by the above observation, since $b \meet b' \leq b$ and $b \meet b' \leq b'$, $\Theta_b\subseteq\Theta_{b\wedge b'}$ and $\Theta_{b'}\subseteq \Theta_{b\wedge b'} $. Hence, $C_p$ is a directed family of congruences of $\alg C$ and so $\Theta_p=\displaystyle\bigcup_{b\in p}\Theta_b$ is a congruence of $C$.
\end{proof}

Moreover,

\begin{lemma}
 $\displaystyle\bigcap_{p\in\Max(\vv B(\mathcal {MV}(\alg W)))}\Theta_p=\{(c,c)\ | \ c\in C\}$ .
\end{lemma}
\begin{proof} 
By Lemma \ref{lemma: wajesberg components of the w.b.p.} and the definition of $\vv B(\alg W)$, it follows that $\vv B(\alg W)$ is subdirect product of the family $\{ \vv B(\alg W/\langle p \rangle ) \}_{p \in \Max(\vv B(\mathcal {MV}(\alg W)))}$.  Therefore, suppose that $(c, c' )\in \bigcap_{p\in\Max(\vv B(\mathcal {MV}(\alg W)))}\Theta_p$; then for any $p \in \Max(\vv B(\mathcal {MV}(\alg W)))$, there exists a $b_p \in p$ such that $H_{b_p}(c)=H_{b_p}(c')$. By Lemma \ref{lemma: join becomes meet in Hb} and the above observation about $\vv B(\alg W)$, following the strategy of the proof of Lemma 2.3.6 in \cite{UgoliniPhD}, one would get that $c=c'$ and so the thesis.

\end{proof}

To simplify the notation, let $\alg W/p$ be $\alg W/\langle p \rangle $ and let $\alg C/p$ be the quotient of $\alg C$ via the congruence $\Theta_p$. From the above lemma, it directly follows
\begin{corollary}\label{lemma: cancellative components of the wbp}
	$\alg C$ is a subdirect product of the family $\{\alg C/p\}_{p \in \vv {Max}(\vv B(\mathcal {MV}(\alg W)))}$. 
\end{corollary}

Notice that by Lemma \ref{lemma: wajesberg components of the w.b.p.}, for any $p \in \vv{Max}(\vv B(\mathcal {MV}(\alg W)))$, $\alg W/p$ is a subdirectly irreducible algebra in $\vv V(\alg \L_n)$; hence in order to define a map $\to_p: \vv B( W/ p)\times C/p \to C/p$ it suffices to define it whenever $ W/p = \L_n$. Moreover, observe that $\vv B(\alg \L_n)=\{0, 1\}$. 
Hence, let $\to_p: \L_n \times C/p \to C/p$ be the map such that for any $c \in C$, 
$$
1/p \to_p c/p = c/p \qquad 0/p \to_p c/p =1/p
$$
Notice that it follows 
\begin{proposition}
For any $p \in \vv {Max}(\vv B(\mathcal {MV}(\alg W)))$, $(\alg W/ p, \alg C / p , \to_p)$ is a good triple. 
\end{proposition}

Nicely, when performing the construction on the good triple $(\alg W/ p , \alg C/p, \to_p)$ the resulting algebra is indeed an algebra of $\PHn$.
Recall that given two hoops, $\alg A$ and $\alg B$, the {\em ordinal sum} of $\alg A$ and $\alg B$, denoted by $\alg A \oplus \alg B$ is the algebra having as domain the poset sum between $\alg A \setminus \{1_A\}$ and $\alg B$ with $1_A=1_B$ and as operations the extensions of the ones of $\alg A$ and $\alg B$ as follows: if $x \in A$ and $y \in B$, then 
$$
x \cdot y= x, \qquad x \to y =1 \qquad \mbox{ and }\qquad y \to x = x
$$
\begin{remark}
	In what follows, we allow the ordinal sum between trivial algebras. In particular, if $\alg A$ is the trivial algebra, then $\alg A \oplus \alg B=\alg B$. This stylistic choice follows again from the fact that $\alg W/p$ is trivial in case $p=\vv B(W)$.
\end{remark}

\begin{lemma}\label{lemma: equality with ordinal sum in the s.i.}
	For any $p \in \vv {Max}(\vv B(\mathcal {MV}(\alg W)))$, $\alg W/p \otimes_p \alg C/p \cong \alg \L_k^+ \oplus \alg C/p$ for some $k$ that divides $n$ or for $k=0$.  
\end{lemma}
\begin{proof}
	Notice that as already shown in Lemma \ref{lemma: wajesberg components of the w.b.p.}, given $p \in \vv {Max}(\vv B(\mathcal {MV}(\alg W)))$, $\alg W/ p \cong \alg L_k^+$ for some $k$ that divides $n$ or for $k=0$ (in this case $\alg \L_0^+$ is the trivial algebra). Hence, 
	$$
	\alg W/p \otimes_p \alg C/p \cong \alg \L_k^+\otimes_p \alg C/p.
	$$
	Moreover, notice that in this case it is possible to choose as representatives of the equivalence classes elements either of the form $[w, 1]$ with $w \in \L_k$ or $[1, c]$ with $c \in C/p$. 
	Indeed, by definition of $\sim$, $(w,c)\sim (w',c')$ iff $w=w'$ and $h_{b(w)}(c)=h_{b(w)}(c')$. Now in $\alg \L_k^+$, $b(w)$ is $1$ when $w=1$ otherwise $b(w)=0$. Hence, if $w=1$, $(w,c)\sim (w',c')$ iff $w=w'=1$ and $c=c'$ since $h_1(x)=x$ while if $w < 1$, $(w,c)\sim (w',c')$ iff $w=w'$ since $h_b(w)(c)=h_b(w)(c')=1$ by the fact that $h_{0}(x)=1$; thus one can just take $c=1$.
	
	 Keeping this in mind and recalling that every element $x$ in an algebra $\alg A$ in $\PHn$ can be written as $x=w\meet c$ with $w \in W(A)$ and $c \in C(A)$, let 
	\begin{equation*}
		f: \alg \L_k^+ \otimes_p \alg C/p \to \alg \L_k^+ \oplus \alg C/p
	\end{equation*}
	\begin{equation*}
		[w,c]\mapsto w \meet c.
	\end{equation*}
	Let us first show that $f$ is a homomorphism. Notice first that $f[1, 1]=1 \meet 1=1$. Take $[w,c], [w',c'] \in \alg \L_k^+ \otimes_p \alg C/p$; we would like to check that $f$ preserves products and implications. 
	
	Recall that $[w, c ]\Rightarrow [w', c']=[w \to w', h_{b(w \cdot w')}(c \to c')]$; thus to show that $f$ preserves implications, one needs to consider four different cases. 
	\begin{itemize}
		\item If $w=w'=1$, then 
		$$
		f([1, c]\Rightarrow [1, c'])=f([1, c \to c'])=c \to c'=f([1, c]) \to f([1, c']).
		$$
		where the second equality follows from the fact that $h_{b(1)}(x)=x$.
		\item If $c=c'=1$, then 
		$$
		f([w, 1]\Rightarrow [w', 1])=f([w \to w', 1])=w \to w' = f([w, 1])\to f([w',1])
		$$
		where the second equality follows from the fact that $h_{b}(1)=1$.
		\item If $w=1$ and $c'=1$, then $f([1, c]\Rightarrow [w', 1])=f([1 \to w', h_{b(w)}(c \to 1)])=f([w', 1])= w'$ and $f([1,c]) \to f([w', 1])=c \to w '= w'$, by definition of ordinal sum. 
		\item If $c=1$ and $w'=1$, then $f([w, 1]\Rightarrow [1, c'])=f([w \to 1, h_{b(w)}(1 \to c'))=f([1, h_{b(w)}(c')])=h_{b(w)}(c')$ and $f([w, 1])\to f([1, c'])=w \to c'$. Now, in case $w=1$, then $b(w)=1$ and so $h_{b(w)}(c')=c'=1 \to c' = w \to c'$ while if $w < 1$, then $b(w)=0$ getting $h_{b(w)}(c')=1=w \to c'$, by definition of the operations in the ordinal sum construction. 
		
	\end{itemize}
	It is left to show that $f$ preserves the products. Recall that 
	$$
	[w,c]\odot [w',c']=[w \cdot w', h_{b(w \cdot w')}(c \cdot c')\meet h_{b(w)\to b(w')}(c' \to c)\meet h_{b(w')\to b(w)}(c \to c')].
	$$

and that $h_b(1)=1$ and $h_1(x)=x$. Again, one needs to consider four cases. 
\begin{itemize}
	\item If $w=w'=1$, then $f([1, c]\odot [1, c'])=f([1, (c \cdot c') \meet (c \to c')\meet (c' \to c)])= f([1, c \cdot c'])=c \cdot c'=f([1, c]) \cdot f([1, c'])$.
	\item If $c=c'=1$, then $f([w, 1]\odot [w',1])=f([w \cdot w', 1])=w \cdot w'=f([w,1])\cdot f([w',1])$.
	\item If $w=1$ and $c'=1$, then $f([1, c]\odot [w', 1])=f([w', h_{b(w')}(c)\meet h_{1 \to b(w')}(1 \to c)\meet h_{b(w')\to 1}(c \to 1)])=f([w', h_{b(w')}(c)])=w' \meet h_{b(w')}(c)$ and $f([1,c])\cdot f([w', 1])=c \cdot w'$. Now if $w'=1$, then $b(w')=1$ so 
	$$
	w' \meet h_{b(w')}(c)=1 \meet c=c= c \cdot 1= c \cdot w'
	$$
	while if $w' < 1$, then $b(w')=0$ getting 
	$$
	w' \meet h_{b(w')}(c)=w' \meet 1= w'=c \cdot w'
	$$
	where the last equality follows from the definition of the operations in an ordinal sum. 
  \item If $c=1$ and $w'=1$, the proof follows with a strategy similar to the previous point.
\end{itemize}
Hence, $f$ is a homomorphism. It is left to show that it is injective and surjective, which follows from the fact that the representatives of an equivalence class are either of the form $[w,1]$ or $[1,c]$. 
\end{proof}
Hence, 
\begin{corollary}\label{corll: members of the wbp are in PHn}
	If $p \in \vv{Max}(\vv B(\mathcal {MV}(\alg W)))$, $\alg W/p \otimes_p \alg C/p$ is an algebra in $\PHn$.
\end{corollary}

Moreover, observe that if one considers a good triple, we get the following result: 
\begin{lemma}\label{lemma: def of the external arrow in the quotient}
Let $(\alg W, \alg C, \to_e)$ be a good triple; given $p \in \vv {Max}(\vv B(\mathcal {MV}(\alg W)))$, for any $(b, c) \in \vv B(W)\times C$,
$$
(b \to_e c)/p = b/p \to_p c/p.
$$
\end{lemma}

\begin{proof}
The proof follows using a similar strategy to the proof of Lemma 4.3.8 in \cite{UgoliniPhD}. Recall that $b/p\in\{0/p,1/p\}$.

Assume first that $b/p=0/p$, then $b/p\to_p c/p=1/p$. So, one needs to show that $(b\to_e c)/p=1/p$ which holds iff there exists $ b'\in p  $ such that $ H_{b'}(b\to_e c)=H_{b'}(1)=1$.

Take $b'=\neg b$; then $b'/p=\neg b/p=\neg0/p=1/p$ $\Rightarrow b'\in p$. Notice that since $b\in B(W)$, $\neg b\notin B(W)$, getting 
\begin{align*}
H_{b'}(b\to_e c)=\bigl(\neg b'\to_e(b\to_e c)\bigr)\to(b\to_e c)=\bigl(b\to_e(b\to_e c)\bigr)\to(b\to_e c)=1,
\end{align*}
as wished.

Assume now $b/p=1/p$, then $b/p \to_p c/p=c/p$. Hence we must show that $(b\to_e c)/p=c/p$ which holds iff there exists a $b' \in p$ such that $H_{b'}(b\to_e c)=H_{b'}(c)$. Notice that it suffices to take $b'=b$. Indeed, since $b\in \vv B(W)$ ,
\[
H_{b'}(b\to_e c)
=b\to_e(b\to_e c)=b\to_e c=H_{b'}(c),
\]
as wished.
\end{proof}

We are now ready to show the main theorem. Notice that the strategy of the proof is essentially the one of Theorem 4.3.17 in \cite{UgoliniPhD}, but adapted to this particular setting.
\begin{theorem}\label{thm: from good triples to correct algebras}
	Let $(\alg W, \alg C, \to_e)$ be a good triple; then $\alg W \otimes_e \alg C$ is an algebra in $\PHn$. Moreover, $\alg W$ is its Wajsberg skeleton and $\alg C$ is its radical.
\end{theorem}
\begin{proof}
	Let us define 
	\begin{equation*}
	 f: \alg W \otimes_e \alg C \to \prod_{p \in \vv {Max}(\vv B(\mathcal {MV}(\alg W)))} \alg W/p \otimes_p \alg C/p
	\end{equation*}
	\begin{equation*}
	 [w,c] \mapsto ([w/p, c/p])_{p \in \vv {Max}(\vv B(\mathcal {MV}(\alg W)))}
	\end{equation*}
It suffices to show that the map $f$ is an injective homomorphism. First let us show that the map $f$ is injective. Suppose that $f([w,c])=f([w',c'])$, then for any $p \in \Max(\vv B(\mathcal {MV}(\alg W)))$, $(w/p, c/p)=(w'/p, c'/p)$, meaning that $w/p=w'/p$ and $h_{b(w/p)}(c/p)=h_{b(w/p)}(c'/p)$. Hence, $w=w'$ since $\alg W$ is a subdirect product of $\{W/p\}_{p \in \Max(\vv B(\mathcal {MV}(\alg W)))}$; moreover, by Lemma \ref{lemma: def of the external arrow in the quotient},
	$$
	(h_{b(w)}(c))/p=h_{b(w/p)}(c/p)=h_{b(w/p)}(c'/p)=(h_{b(w)}(c'))/p
	$$
	getting $h_{b(w)}(c)=h_{b(w)}(c')$ since $\alg C$ is a subdirect product of $\{\alg C/p\}_{p \in \Max (\vv B(\mathcal {MV}(\alg W)))}$, which implies that $[w,c]=[w',c']$. Thus, $f$ is injective.
%
%
%
	It is left to show that $f$ is a homomorphism. Since by Lemma \ref{lemma: def of the external arrow in the quotient}, $b \to_e c= (b/p \to_p c/p)_{p \in \vv {Max}(\vv B(\mathcal {MV}(\alg W)))}$, the fact that $f$ is a homomorphism follows from the fact that $\Theta_p$ is a congruence for $\alg C$ for any $p \in  \vv {Max}(\vv B(\mathcal {MV}(\alg W)))$ (Theorem \ref{thm: theta p is a congruence}). Thus, by Corollary \ref{corll: members of the wbp are in PHn}, $\alg W \otimes_e \alg C$ is an algebra in $\PHn$. 
	
	We would like to show now that $\alg W$ is the Wajsberg skeleton of $\alg W \otimes_e \alg C$. Notice that an element $[w,c] \in \vv M(\alg  W \otimes_e \alg C)$ iff $[w,c]=m([w,c])$. Let us define the map $\omega: \alg W \to \vv M(\alg W \otimes_e \alg C)$ as $\omega(w)=[w, 1]$. First notice that the map is well defined since $[w,1]$ is a Wajsberg element. Indeed, 
	\begin{align*}
		m([w,1])&=([w,1]^n \Rightarrow [w,1]^{n+1}) \Rightarrow [w,1]\\
		&=([w^n,1]\Rightarrow [w^{n+1},1])\Rightarrow [w,1]\\
		&=[(w^n \to w^{n+1}), 1]\Rightarrow [w,1]\\
		&=[1,1] \Rightarrow [w,1]=[w,1]
	\end{align*}
where the first equality follows from the fact that $[x,1]^k=[x^k, 1]$ for any $k \in \mathbb N$, the second one from the fact that $h_b(1)=1$ and the	 third one from the fact that, since $\alg W$ is an $n$-Wajsberg hoop, $\alg W \models x^n=x^{n+1}$. Moreover, notice that if $[w,c]$ is a Wajsberg element, then $[w,c]=[w,1]$ since for any $p \in \vv {Max}(\vv B(\mathcal {MV}(\alg W)))$, $(w/p, c/p)\sim (w/p, 1/p)$; thus, $\omega$ is surjective. Injectivity follows straightforwardly from the fact that if $w \neq w'$, then $[w,1]\neq [w',1]$, by definition of $\sim$. 

Thus, it is left to show that $\omega$ is a homomorphism. First, let us show that $\omega$ respects the product. 
	\begin{align*}
		\omega(w)\odot \omega(w')&=[w,1]\odot [w',1]\\
		&=[w \cdot w', 1]\\
		&=\omega(w \cdot w')
	\end{align*}
	where the second equality follows from the fact that $h_b(1)=1$. 
	Lastly, let us show that $\omega$ respects the implication. 
	\begin{align*}
	\omega(w)\Rightarrow \omega(w')&=[w,1]\Rightarrow [w',1]\\
	&=[w \to w', 1]\\
	&=\omega(w \to w')
	\end{align*}
	where the second equality follows again from the fact that $h_b(1)=1$.
Thus, $\alg W$ is the Wajsberg skeleton of $\alg W \otimes_e \alg C$. 

The, let us then show that $\alg C$ is the radical of $\alg W \otimes_e \alg C$. Recall that $[w,c] \in \vv C(\alg W \otimes_e \alg C)$ iff $m([w,c])=1$. Let $\gamma: \alg C \to \vv C(\alg W \otimes_e \alg C)$ such that $\gamma(c)=[1,c]$. Notice first that $\gamma$ is well-defined since $[1,c]$ is an element of the radical. Indeed
\begin{align*}
	m([1,c])&=([1, c]^n\Rightarrow [1,c]^{n+1}) \Rightarrow [1,c]\\
	&=([1, c^n] \Rightarrow [1, c^{n+1}]) \Rightarrow [1,c]\\
	&=[1, c]\Rightarrow [1,c]=[1,1]
\end{align*}
where the second equality follows from the fact that, by definition of the product, $[1,c]^k=[1,c^k]$ for $k \in \mathbb N$ and the third from the fact that $h_1(x)=x$ and by cancellativity of $c$. Notice again that if $[w,c]$ is an element of the radical, then $[w,c]=[1,c]$ since for any $p \in \vv {Max}(\vv B(\mathcal {MV}(\alg W)))$, $(w/p, c/p)\sim (1/p, c/p)$; thus, $\gamma$ is surjective. Moreover, injectivity follows from the definition of $\sim$. 

It is left to show that $\gamma$ is a homomorphism. Take $c, c' \in \alg C$, then 
\begin{align*}
\gamma(c)\odot \gamma(c')&=[1, c]\odot [1,c']\\
&=[1, (c\cdot c')\meet (c \to c')\meet (c' \to c)]\\
&=[1, c \cdot c']\\
&=\gamma(c \cdot c')	
\end{align*}
and

\begin{align*}
	\gamma(c)\Rightarrow \gamma(c')&=[1,c]\Rightarrow [1,c']=[1, c \to c']=\gamma(c \to c')
\end{align*}
as wished. 
	\end{proof}



Recall that $\mathcal T$ is the category whose objects are good triples and whose morphisms are the good morphism pairs. 
We are now ready to define the functor $\Psi: \mathcal T \to \PHn$ and show that the pair $(\Phi, \Psi)$ forms a categorical equivalence.

Thus, let $\Psi: \mathcal T \to \PHn$ be the map such that, given a good triple $(\alg W, \alg C, \to_e)$ and a good morphism pair $(f, g): (\alg W, \alg C, \to_e)\to (\alg W', \alg C', \to_e')$,
\begin{align*}
	&\Psi((\alg W, \alg C, \to_e))=\alg W \otimes_e \alg C\\
	&\Psi((f,g))([w,c])=[f(w), g(c)].
\end{align*}
	First of all, we would like to show that the map above defined is indeed a functor. 
	
\begin{theorem}
	The map $\Psi: \mathcal T \to \PHn$ is a functor.
\end{theorem}
\begin{proof}
	By Theorem \ref{thm: from good triples to correct algebras}, given a good triple $(\alg W, \alg C, \to_e)$, $\Psi((\alg W, \alg C, \to_e))$ is an algebra in $\PHn$. Thus, $\Psi$ respects the objects. 
	
	Consider $(f, g): (\alg W, \alg C, \to_e)\to (\alg W', \alg C', \to_e')$ to be a good morphism pair; then we need to show that $\Psi((f,g)): \Psi((\alg W, \alg C, \to_e))\to \Psi((\alg W', \alg C', \to_e'))$ is a homomorphism in $\PHn$. Take $[w,c], [w',c']\in \alg W \otimes_e \alg C$, then, we would like to show that $\Psi((f,g))([w,c]\ast [w',c'])=\Psi((f,g))([w,c])\ast \Psi((f,g))([w',c'])$ where $\ast \in\{ \odot, \Rightarrow \}$. To simplify the notation, let us denote with $b$ and $b'$, $b(w)$ and $b(w')$ respectively.
	Hence, 
	\begin{small}
	\begin{align*}
		\Psi((f,g))([w,c]\odot [w',c'])&=\Psi((f,g))[w \cdot w', h_{bb'}(c \cdot c') \meet h_{b \to b'}(c' \to c)\meet h_{b' \to b}(c \to c')]\\
		&=[f(w \cdot w'),g( h_{bb'}(c \cdot c') \meet h_{b \to b'}(c' \to c)\meet h_{b' \to b}(c \to c'))]\\
		&=[f(w)\cdot f(w'), g(h_{bb'}(c \cdot c'))\meet g(h_{b \to b'}(c' \to c))\meet g( h_{b' \to b}(c \to c')))]\\
		&=\Bigl[f(w)\cdot f(w'), h_{f(b)f(b')}(g(c) \cdot g(c')))\meet h_{f(b)\to f(b')}(g(c') \to g(c))\\
        &\qquad\meet h_{f(b') \to f(b)}(g(c) \to g(c'))\Bigr]\\
		&=[f(w),g(c)]\odot [f(w'), g(c')]\\
		&=\Psi(f,g))([w,c])\odot \Psi(f,g))([w',c'])
	\end{align*}
	\end{small}
	where the third equality follows from the fact that $f$ and $g$ are homomorphisms and the fourth both by the fact that $f$ and $g$ are homomorphisms and from the compatibility condition, i.e. $g(h_b(c))=h_{f(b)}(g(c))$; moreover, 
	\begin{align*}
		\Psi((f,g))([w,c]\Rightarrow [w',c'])&=\Psi((f,g))([w \to w', h_{bb'}(c \to c')])\\
		&=[f(w \to w'), g (h_{bb'}(c \to c'))]\\
		&=[f(w)\to f(w'), h_{f(b)f(b')}(g(c)\to g(c'))]\\
		&=[f(w), g(c)]\Rightarrow [f(w'),g(c')]\\
		&=\Psi((f,g))([w,c])\Rightarrow \Psi((f,g))([w',c'])
	\end{align*}
	where the third equality follows both by the fact that $f$ and $g$ are homomorphisms and by the compatibility condition expressed above. 
	Thus, $\Psi((f,g))$ is a homomorphism in $\PHn$. 
	
	It is left to show that $\Psi$ preserves the identity map and composition. Notice that the identity map is obviously preserved; moreover the fact that composition is preserved follows by the fact that given two good morphism pairs $(f, g): (\alg W, \alg C, \to_e)\to (\alg W', \alg C', \to_e')$ and $(f',g'): (\alg W', \alg C', \to_e')\to (\alg W'', \alg C'', \to_e'')$, the composition is defined componentwise. 
	\end{proof}

It is left to show that the pair $(\Phi, \Psi)$ forms a categorical equivalence. 
\begin{definition}\label{def: properties of functors}
	Let $\mathcal C$ and $\mathcal D$ be two categories and let $\Phi: \mathcal C \to \mathcal D$ be a functor between them. Then we say that the functor $\Phi$ is: 
	\begin{itemize}
		\item {\em faithful} if it is injective on the morphisms, meaning that for any object $C, C' \in \mathcal C$ and morphisms $f, g : C \to C'$ with $f \neq g$, $\Phi(f)\neq \Phi(g)$;
		\item {\em full} if it is surjective on the morphisms, i.e.\ given $C, C' \in \mathcal C$ and $g: \Phi(C)\to \Phi(C')$, there exists a morphism $f \in \mathcal C$ such that $\Phi(f)=g$;
		\item {\em essentally surjective} if it is surjective on the objects; more precisely, given $D \in \mathcal D$, there exists an object $C \in \mathcal C$ such that $\Phi(C)=D$.
		\item a {\em  categorical equivalence} if it is full, faithful and essentially surjective.
	\end{itemize}
\end{definition}
Therefore, to show that $\mathcal T$ and $\PHn$ are categorically equivalent is suffice to show that $\Psi$ is full, faithful and essentially surjective.

\begin{theorem}\label{theorem: categorical equivalence}
	The pair of functors $(\Phi, \Psi)$ defines a categorical equivalence between the algebraic category $\PHn$ and the category $\mathcal T$.
\end{theorem}
\begin{proof}
To prove the claim, it suffice to show that the functor $\Psi$ is indeed full, faithful and essentially surjective, by Definition \ref{def: properties of functors}. The fact that $\Psi: \mathcal T \to \PHn$ is full and faithful follows exactly as in the proof of Lemma 4.4.6 in \cite{UgoliniPhD}; therefore it left to show that it is essentially surjective.

Hence, let $\alg A \in \PHn$; then we would like to show that $\alg A \cong \vv M(\alg A) \otimes_e \vv C(\alg A)$ where the external implication is exactly the restriction of the implication on $\alg A$ to $\vv B(A)\times \vv C(A)$, i.e.\ given any $b \in \vv B(W(A))$ and $c \in \vv C(A)$, $h_b(c)=b \to c$. Recall that any element $x \in \alg A$ can be written as $x=m(x)\meet c(x)$ with $m(x)\in \vv M(A)$ and $c(x)\in \vv C(A)$. Thus, let us define, as in Lemma 4.4.7 \cite{UgoliniPhD}, the map $\alpha: \alg A \to \vv M(\alg A)\otimes_e \vv C(\alg A)$ such that $$\alpha(x)=[m(x), c(x)].$$
	Notice that by the previous observation and by Theorem \ref{thm: from good triples to correct algebras}, the map is well-defined and injective. Moreover, it can be shown that it is surjective. Indeed, take $[v, d]\in \vv M(\alg A)\otimes_e \vv C(\alg A)$; by definition of the ordering, $[v,d]= [m(v \meet d), c(v \meet d)]$ since $v=m(v \meet d)=v$ because $m$ is a retraction term and the fact that $h_{b(v)}(d)=h_{b(v)}(c(v \meet d))$ can be easily checked in $\alg \L_n \oplus C_\omega$, since this is an equation and it holds there. Hence, for any $[w, c]\in \vv M(\alg A)\otimes_e \vv C(\alg A)$, there exists an $x \in \alg A$ with $x=w \meet c$ such that $\alpha (x)=[w,c]$.
		
Thus, it is left to show that $\alpha $ is a hoop-morphism. To do so, we first need to prove two technical claims. Let $x, y \in \alg A$, then $x=m(x)\meet c(x)$ and $y=m(y)\meet c(y)$; to simplify the notation, let us denote with $m, m', c$ and $c'$ the terms $m(x), m(y), c(x)$ and $c(y)$ respectively. Moreover, let us denote with $b$ and $b'$ the Boolean terms $b(m(x))$ and $b(m(y))$ respectively. Lastly, let us put $h_b(x)=b \to x$ where $b$ is a Boolean element of $\alg A$ and $x$ a cancellative element in $\alg A$. 
\begin{claim}
	$x \cdot y = (m\cdot m') \meet (h_{bb'}(c \cdot c')\meet h_{b \to b'}(c' \to c)\meet h_{b' \to b}(c \to c'))$
\end{claim}
\begin{proof}
First of all observe that $m\cdot m' \in \vv M(A)$ while $h_{bb'}(c \cdot c')\meet h_{b \to b'}(c' \to c)\meet h_{b' \to b}(c \to c')\in \vv C(A)$. Using the fact that $x=m \meet c$ and $y=m' \meet c'$, our claim is equivalent to  
$$
(m \meet c)\cdot (m' \meet c')= (m\cdot m') \meet (h_{bb'}(c \cdot c')\meet h_{b \to b'}(c' \to c)\meet h_{b' \to b}(c \to c'))
$$
Since this is an equation, it suffices to check that it holds in the generator $\alg \L_n^+ \oplus \alg C_\omega$ and to do so we need to consider different cases. To lighten the notation, let us denote with $B$ the right hand side of the equation above.

Recall that if $x \in \L_n \setminus \{1\}$, then $b(x)=0$.



\begin{itemize}
	\item If $m, m' \in \vv B(\L_n^+)$, then

\begin{itemize}
	\item if $m=m'=1$, then $(m \meet c)\cdot (m' \meet c')=c \cdot c'$ and $B=(c \cdot c' )\meet (c \to c')\meet (c' \to c)=c \cdot c'$;
	\item if one between $m$ and $m'$ is equal to $0$, then $(m \meet c)\cdot (m' \meet c')=0$ and $B=0$ since $m\cdot m'=0$;
\end{itemize}
\item If $m=0$ and $m' \in \L_n^+ \setminus \{0,1\}$, then $b'=0$, getting that $(m \meet c)\cdot (m' \meet c')=0$ and $B=0$ since $m\cdot m'=0$. We get the same situation if $m \in \L_n \setminus \{0,1\}$ and $m' =0$. 
\item If $m=1$ and $m'\in \L_n^+\setminus \{0,1\}$, then $b'=0$; so $(m \meet c)\cdot (m'\meet c')=c\cdot(m' \meet  c')=m'$ and $B=m' \meet (c \to c')=m'$. 
\item If $m \in \L_n^+ \setminus \{0,1\}$ and $m'=1$, then $b=0$, obtaining  $(m \meet c)\cdot (m'\meet c')=(m\cdot c)\meet c'=m$ and $B=m \meet (c' \to c)= m$ 
\item If $m, m' \in \L_n^+ \setminus \{0,1\}$, then both $b$ and $b'$ are $0$; hence $(m \meet c)\cdot (m'\meet c')=m \cdot m'$
and $B=m \cdot m'$.
\end{itemize}
\end{proof}
It is left to show the second technical result. 
\begin{claim}
	$x \to y = (m \to m')\meet (h_{bb'}(c \to c'))$.
\end{claim}
\begin{proof}
Notice once again that $(m \to m')$ belongs to $\vv M(\alg A)$ and $h_{bb'}(c \to c') \in \vv C(\alg A)$; moreover, since again $x= m \meet c$ and $y=m' \meet c'$, our claim is equivalent to 

$$
(m \meet c)\to (m' \meet c')=(m \to m')\meet (h_{bb'}(c \to c'))
$$
Since this is an equation, it suffices to check it on $\alg \L_n^+ \oplus \alg C_\omega$. To lighten the notation, let us put $A= (m \meet c)\to (m' \meet c')$ and with $B= (m \to m')\meet (h_{bb'}(c \to c'))$.

\begin{itemize}
	\item If $m, m' \in \vv B(\L_n ^+)$, then 
	\begin{itemize}
	\item if $m=m'=1$, then $A=c \to c'$ as well as $B$;
	\item if $m=m'=0$, then $A=1$ as well as $B$; 
	\item if $m=1$ and $m'=0$, then $A=c \to 0 =0$ and $B=0 \meet 1=0$;
	\item if $m=0$ and $m'=1$, then $A=0 \to c=1$ and $B=1 \meet 1 =1$.
	\end{itemize}
	\item If $m=0$ and $m' \in \L_n^+ \setminus \{0,1\}$, giving  $A= 0 \to (m' \meet c')=0 \to m'=1$ and $B=(0 \to m')\meet 1=1$.
	\item If $m \in \L_n^+ \setminus \{0,1\}$ and $m'=0$, we have that $A=(m \meet c)\to 0=m \to 0$ and, $B=(m \to 0)\meet 1=m \to 0$.
	\item If $m=1$ and $m' \in \L_n^+ \setminus \{0,1\}$, $A=c \to (m' \meet c')=c \to m'=m'$ and, since $b'=0$, $B=(1 \to m')\meet 1=m'$.
	\item If $m \in \L_n^+ \setminus \{0,1\}$ and $m'=1$, $A=(m \meet c)\to c'=m \to c'=1$ and, since $b'=0$, $B=(m \to 1)\meet 1=1$.
	\item If $m \in \L_n^+ \setminus \{0,1\}$ and $m' \in \L_n^+ \setminus \{0,1\}$, $A=m \to m'$, $b=b'=0$ giving $B=(m \to m')\meet 1=m \to m'$.
\end{itemize}
\end{proof}
Thus, thanks to Claim 1 and Claim 2 and recalling that in $\vv M(\alg A)\otimes_e \vv C(\alg A)$ the external implication is exactly the restriction of the implication on $\alg A$ to $\vv B(A)\times \vv C(A)$, we have that given $x, y \in \alg A$, with $m(x)=w, c(x)=c, m(y)=w',c(y)=c', b(m(x))=b$ and $b(m(y))=b'$,
\begin{align*}
	\alpha (x \cdot y)&=\alpha ((w\cdot w') \meet (h_{bb'}(c \cdot c')\meet h_{b \to b'}(c' \to c)\meet h_{b' \to b}(c \to c'))\\
	&=[w\cdot w',h_{bb'}(c \cdot c')\meet h_{b \to b'}(c' \to c)\meet h_{b' \to b}(c \to c') ]\\
	&=[w, c]\odot [w',c']\\
	&=\alpha (x)\odot \alpha (y),
\end{align*}
and
\begin{align*}
	\alpha(x \to y) &= \alpha ((w \to w')\meet (h_{bb'}(c \to c')))\\
	&=[w \to w', h_{bb'}(c \to c')]\\
	&=[w, c]\Rightarrow [w',c']\\
	&=\alpha (x)\Rightarrow \alpha(y)
\end{align*}
as wished. Hence, $\alpha$ is a bijective homomorphism getting that the functor $\Psi$ is essentially surjective.
\end{proof}

\section{Some applications}
In this section, we will show some applications of the above defined categorical equivalence. For the rest of the section, let us fix an $n \in \mathbb N$.\subsection{Weak Boolean product representation for $\PHn$ algebras}
Subvarieties of BCIRLs are congruence distributive, so they have the \emph{Boolean Factor Congruence property} or BFC, meaning that the set of factor congruences of any algebra is a distributive sublattice of its congruence lattice. This notion has been introduced by Chang, J\'onsson and Tarski \cite{CJT}. Nicely, in varieties with the BFC, algebras can be characterized using, to some extent, the Stone representation theorem for Boolean algebras. Indeed algebras with constants in varieties with the BFC are representable as \emph{weak Boolean products} of directly indecomposable algebras \cite{Comer}. To be more precise, 

\begin{definition}
A {\em weak Boolean product} of a family $\{\alg A_i\}_{i \in I}$ of algebras is a
subdirect product $A \leq \prod_{i \in I} \alg A_i$, where $I$ can be endowed with a Boolean space topology such that:
\begin{enumerate}
	\item the set $\llbracket x=y \rrbracket=\{i \in I:a_i =b_i\}$ is open for all $a,b\in A$;
	\item if $a,b \in A$ and $N \subseteq I$ is clopen, then the element $c$, defined by $c_i =a_i$ for $i \in N$ and $c_i =b_i$ for $i \in I \setminus N$, belongs to A.
\end{enumerate}
\end{definition}

 Thus, each algebra in a subvariety of BCIRLs can be represented as a weak Boolean product of directly indecomposable algebras over the Stone space of its Boolean skeleton.  More precisely: 
 
 \begin{theorem}[\cite{CignoliTorrens12}]
 	Let $\alg A$ be a BCIRL. Then $\alg A$ is representable as the weak Boolean product of the family $$\{\alg A/Fil_{\alg A}(U) : U \mbox{ is an ultrafilter of } \vv {B}(\alg A)\},$$  over the Boolean space given by the Stone topology on the ultrafilters of $\vv B(\alg A)$.
 \end{theorem}
 
 In varieties of non 0-bounded residuated lattices, one does not have Boolean subalgebras anymore, and while a weak Boolean product representation exists by general results (CIRLs are still congruence distributive), in general we do not have many examples of effective description in varieties having just the constant $1$. In \cite{GiustariniManfucciUgolini25} and \cite{AglianoManfucci26}, the authors provided a description of free algebras via weak Boolean products of varieties in the $0$-free language and as far as we are aware, these are the only examples in the literature. 
 The property that makes these varieties so special is that the Boolean retraction term can be equivalently written in the $0$-free language. 

Hence, the goal of this section is to use the categorical equivalence between the algebraic category $\PHn$ and the category of good triples to give a description of every algebra in $\PHn$ as weak Boolean product of the family $\{\vv M(\alg A)/\langle p \rangle \oplus_p \vv C(\alg A)/\Theta_p \}_{p \in \Max(\vv B(\mathcal {MV}(\vv M(\alg A))))}$. To do so, we first need a technical lemma. 

\begin{lemma}\label{lemma: patching in wbp}
Let $(\alg W, \alg C, \to_e)$ be a good triple and let $ p  \in \Max(\vv B(\mathcal {MV}(\alg W)))$; then 
$$
H_b(c)/\Theta_p=\left \{ \begin{array}{ll}
c/p &\mbox{ if } b \in p\\
1/p &\mbox{ if } b \notin p	
\end{array}
\right.
$$
\end{lemma}
\begin{proof}
	Suppose first that $b\in p$. Then $H_b(c)/\Theta_p=c/\Theta_p$ iff there exists a 
$b'\in p$ such that $ H_{b'}(H_b(c))=H_{b'}(c)$.
Notice that it suffices to take $b'=b$, since $H_b(c)=H_b(H_b(c))$.
Indeed, if $b\in \vv B(W)$, the equality follows from (E2) in the definition
of a good triple, while if $b\notin \vv B(W)$, let $d\in \vv  B(W)$ be such
that $b=\neg d$. Then
\begin{align*}
H_b(H_b(c))
&=H_{\neg d}(h_d(c)\to c)\\
&=h_d(h_d(c)\to c)\to(h_d(c)\to c)\\
&=(h_d(h_d(c))\to h_d(c))\to(h_d(c)\to c)\\
&=(h_d(c)\to h_d(c))\to(h_d(c)\to c)\\
&=h_d(c)\to c=H_b(c).
\end{align*}

Suppose now that $b\notin p$. Then $H_b(c)/\Theta_p=1/\Theta_p$ iff there exists a $ b'\in p$ such that $ H_{b'}(H_b(c))=H_{b'}(1)=1$.
Notice that it suffices to take $b'=\neg b$, which belongs to $p$
since $p$ is a maximal filter.

Indeed, if $b\in \vv B(W)$, then $\neg b\notin \vv B(W)$, since $\vv B(\alg W)$ is a
maximal filter of $\vv B(\mathcal {MV}(\alg W))$. Hence $H_b(c)=h_b(c)$ and
$H_{\neg b}(x)=h_b(x)\to x$ and 
\begin{align*}
H_{\neg b}(H_b(c))
&=h_b(h_b(c))\to h_b(c)\\
&=h_b(c)\to h_b(c)=1.
\end{align*}

If instead $b\notin \vv B(W)$, there exists $d\in \vv B(W)$ such that
$b=\neg d$ since again $\vv B(\alg W)$ is a maximal filter for $\vv B(\mathcal {MV}(\alg W))$. Hence $H_b(c)=h_d(c)\to c$ and $H_{\neg b}=h_d$.
Therefore,
\begin{align*}
H_{\neg b}(H_b(c))
&=h_d(h_d(c)\to c)\\
&=h_d(h_d(c))\to h_d(c)\\
&=h_d(c)\to h_d(c)=1.
\end{align*}
\end{proof}

We are then ready to show the main result of this section. 

\begin{theorem}
Every algebra $\alg A\in\PHn$ is a weak Boolean product whose factors are of the form
\[
\vv M(\alg A)/\langle p\rangle \otimes_p \vv C(\alg A)/\Theta_p
\]
for $p\in \Max(\vv B(\mathcal {MV}(\vv M(\alg A)))$.
\end{theorem}

\begin{proof}
By the categorical equivalence of Theorem \ref{theorem: categorical equivalence} $\alg A\cong \vv M(\alg A)\otimes_e \vv C(\alg A)$, where the external implication is just the implication of $\alg A$ restricted to $\vv B(A)\times \vv C(A)$. To lighten the notation, let $\vv M(\alg A)=\alg W$ and $\vv C(\alg A)=\alg C$.

By Theorem \ref{thm: from good triples to correct algebras}, $W\otimes_e C$ is a subdirect product of
\[
\bigl\{W/p\otimes_p C/\Theta_p\bigr\}_{p\in\Max(\vv B(\mathcal {MV}(\alg W)))}
\]
via the map $\Phi$:
\[
\Phi([w,c])=\bigl([w/\langle p\rangle,c/\Theta_p]\bigr)_{p\in\Max(\vv B(\mathcal {MV}(\alg W)))}.
\]
Hence, it suffices to show properties (1) and (2) in the above definition. To lighten the notation, let $S=\Max(\vv B(\mathcal {MV}(\alg W)))$.

Let us start to show property (1). Recall that $N_b=\{p\in S\mid b\in p\}$ is a clopen subset of $S$.

Let $[w,c]$ and $[w',c']$ be in $W\otimes_e C$.
\begin{align*}
\llbracket[w,c]=[w',c']\rrbracket
&=\bigl\{p\in S\mid [w/\langle p\rangle,c/\Theta_p]=[w'/\langle p\rangle,c'/\Theta_p]\bigr\}\\
&=\bigl\{p\in S\mid w/\langle p\rangle=w'/\langle p\rangle\text{ and }h_{b(w)/p}(c/\Theta_p)=h_{b(w)/p}(c'/\Theta_p)\bigr\}\\
&=\bigl\{p\in S\mid w/\langle p\rangle=w'/\langle p\rangle\bigr\}\cap
\bigl\{p\in S\mid h_{b(w)/p}(c/\Theta_p)=h_{b(w)/p}(c'/\Theta_p)\bigr\}.
\end{align*}

Let us first consider the set
\[
\bigl\{p\in S\mid w/\langle p\rangle=w'/\langle p\rangle\bigr\}.
\]
First of all, notice that $x \in \langle p \rangle$ iff  $x^n \in p$. Indeed, since $\langle p \rangle $ is the filter generated by $p$ in $\mathcal {MV}(\alg W)$, then there exists a $b \in p $ such that $b \leq x$. By order preservation of the multiplication, $b^n \leq x^n$ where $x^n$ is a Boolean element and so, since $p$ is a maximal filter in $\vv B(\mathcal {MV}(\alg W))$, $x^n \in p$. Conversely, if $x^n \in p$, then since $x^n \leq x$, $x \in \langle p \rangle$. Keeping this in mind,  
\[
w/\langle p\rangle=w'/\langle p\rangle \mbox{ iff } \bigl(w/\langle p\rangle\to w'/\langle p\rangle\bigr)\wedge
\bigl(w'/\langle p\rangle\to w/\langle p\rangle\bigr)=1/\langle p\rangle \mbox{ iff } (w\to w')\wedge(w'\to w)\in\langle p\rangle
\]
which is equivalent to 
\[
\bigl((w\to w')\wedge(w'\to w)\bigr)^n\in p,
\]

Hence, letting $\beta=\bigl((w\to w')\wedge(w'\to w)\bigr)^n$, we have that
\[
\bigl\{p\in S\mid w/\langle p\rangle=w'/\langle p\rangle\bigr\}=N_\beta,
\]
which is open in $S$.

Consider now
\[
E=\bigl\{p\in S\mid h_{b(w)/p}(c/\Theta_p)=h_{b(w)/p}(c'/\Theta_p)\bigr\}.
\]
Since $b(w)$ is a Boolean element, either $b(w)\in p$ or $b(w)\notin p$.

If $b(w)\notin p$, then $b(w)/p=0/p$ and by definition of the external implication on $W/p\otimes_p C/p$,
\[
h_{0/p}(c/\Theta_p)=h_{0/p}(c'/\Theta_p)=1/p.
\]
Hence, if $b(w)\notin p$, $N_{\neg b(w)}\subseteq E$.

%

If instead $b(w)\in p$, then $b(w)/p=1/p$ and
\[
c/\Theta_p=h_{1/p}(c/\Theta_p)=h_{b(w)/p}(c/\Theta_p)=h_{b(w)/p}(c'/\Theta_p)=h_{1/p}(c'/\Theta_p)=c'/\Theta_p.
\]
Now, by definition of $\Theta_p$, $c/\Theta_p=c'/\Theta_p$ iff there exists $b\in p$ such that $H_b(c)=H_b(c')$.

Hence, when $b(w)\in p$, then, calling $A=\{b \in \vv B(\mathcal {MV}(\alg W)) \ | \ H_b(c)=H_b(c')\}$,
\[
E \cap N_{b(w)}=N_{b(w)}\cap \bigcup_{b \in A}N_b
\]
Indeed suppose that $p \in E \cap N_{b(w)}$, then $b(w) \in p$ and $h_{b(w)/p}(c/\Theta_p)=h_{b(w)/p}(c'/\Theta_p)$, meaning that there exists $b \in p$ such that 
$H_b(c)=H_b(c')$. Hence, $b(w)\in p$ and $p \in N_b$ with $b \in \vv B(\mathcal {MV}(\alg W))$ and $H_b(c)=H_b(c')$; hence $p \in N_{b(w)}\cap \displaystyle\bigcup_{b \in A}N_b.$ For the vice versa, if $p \in N_{b(w)}\cap \displaystyle\bigcup_{b \in A}N_b$, then, $b(w)\in p$ and there exists a $b \in A$ such that $p \in N_b$, meaning that there exists $b \in p$ such that $H_b(c)=H_b(c')$; so $p \in E \cap \in N_{b(w)}$. 

Keeping that in mind, by definition of $N_b$, with $b \in \vv B(\mathcal {MV}(\alg W))$, $S=N_{b(w)}\cup N_{\neg b(w)}$, we have that 
\begin{align*}
	E&=(E \cap N_{b(w)}) \cup (E \cap N_{\neg b(w)} )\\
	&=\left (N_{b(w)}\cap \bigcup_{b \in A}N_b \right ) \cup N_{\neg b(w)}\\
	&=N_{b(w)}\cup N_{\neg b(w)} \cap \left ( \bigcup_{b \in A}N_b \cup N_{\neg b(w)}\right)\\
	&= \bigcup_{b \in A}N_{b} \cup N_{\neg b(w)}
\end{align*}
which is an open set since unions of open sets are open.

Thus,
\[
\llbracket[w,c]=[w',c']\rrbracket
=N_\beta\cap\left(N_{\neg b(w)}\cup\bigcup_{b \in A}N_b\right),
\]
which is an open set in $S$ since intersection of two open sets is open.

It is left to show that property (2) holds, i.e.\ given $N_b$ clopen of $S$ and $[w,c],[w',c']\in W\otimes_e C$, there exists $[w'',c'']\in W\otimes_e C$ such that
\[
[w''/\langle p\rangle,c''/\Theta_p]=
\begin{cases}
[w/\langle p\rangle,c/\Theta_p],&\text{if }p\in N_b,\\
[w'/\langle p\rangle,c'/\Theta_p],&\text{if }p\notin N_b,
\end{cases}
\]
for every $p\in S$.

Let us define $[w'',c'']$ as follows:
\[
c''=H_b(c)\wedge H_{\neg b}(c')\qquad\text{and}\qquad
w''=(b\wedge w)\vee(\neg b\wedge w').
\]
First notice that $c''\in C$ since $H_b$ is an endomorphism on $C$.

Moreover, since $\vv B(\alg W)$ is a maximal filter for $\vv B(\mathcal {MV}(\alg W))$, either $b\in \vv B(W)$ or $\neg b\in \vv B(W)$, meaning that either $b\in W$ or $\neg b\in W$, since $\alg W$ is a  maximal filter for $\mathcal {MV}(\alg W)$. If $b\in \vv B(W)$, then $b\wedge w\in W$, getting that $w''\in W$, while if $\neg b\in B(W)$, $\neg b\wedge w'\in W$, getting $w''\in W$. So $[w'',c'']\in W\otimes_e C$.

Now if $p\in N_b$, then $b\in p$, so
\begin{align*}
[w''/\langle p\rangle,c''/\Theta_p]
&=\bigl[(b/p\wedge w/\langle p\rangle)\vee(\neg b/p\wedge w'/\langle p\rangle),\,
(H_{b}(c))/\Theta_p)\wedge (H_{\neg b}(c'))/\Theta_p\bigr]\\
&=\bigl[(1/p\wedge w/\langle p\rangle)\vee(0/p\wedge w'/\langle p\rangle),\,
c/\Theta_p\wedge1/p\bigr]\\
&=[w/\langle p\rangle,c/\Theta_p],
\end{align*}
where the second equality follows from Lemma \ref{lemma: patching in wbp}.

If instead $p\notin N_b$, then $b\notin p$, so $\neg b\in p$ since $p\in S$, so
\begin{align*}
[w''/\langle p\rangle,c''/\Theta_p]
&=\bigl[(b/p\wedge w/\langle p\rangle)\vee(\neg b/p\wedge w'/\langle p\rangle),\,
(H_{b}(c)/\Theta_p\wedge (H_{\neg b}(c')/\Theta_p\bigr]\\
&=\bigl[(0/p\wedge w/\langle p\rangle)\vee(1/p\wedge w'/\langle p\rangle),\,
1/p\wedge c'/\Theta_p\bigr]\\
&=[w'/\langle p\rangle,c'/\Theta_p],
\end{align*}
where the second equality follows from Lemma \ref{lemma: patching in wbp}.

Therefore, since properties (1) and (2) hold, the claim is settled.
\end{proof}
\begin{remark}
In \cite{AglianoManfucci26}, the authors provided a description of free algebras in $\PHn$ via weak Boolean products. Notice that in case we are considering a free $\PHn$-algebra, our description exactly coincides with the one provided in \cite{AglianoManfucci26}. 
 Indeed, since we are allowing to perform ordinal sum with trivial algebras, the description in \cite{AglianoManfucci26} can be equivalently defined as 
\[
\mathbf{F}_{\mathsf{PH}_n}(X)
\leq
\prod_{p\in\Max(\vv B(\mathcal {MV}(\alg F_{\vv {WH}}(X)))}
\left(\mathbf{L}_{k_p}^{+}\oplus\mathbf{F}_{\mathsf{C}}(X_p)\right)
\]
for a suitable $k_p$ that divides $n$ and $X_p \subset X$ whenever $p \neq \vv B(\alg F_{\vv {WH}}(X))$ and in case $p = \vv B(\alg F_{\vv {WH}}(X))$, $\alg \L_{k_p}=\alg \L_0$ and $X_p = X$. Notice also that that $\vv B(\mathcal {MV}(\alg F_{\vv {WH}}(X)))$ coincide exactly with the free Boolean algebra over the set $X$.
\end{remark}

\subsection{The product hoops case}
Recall that the variety of product algebras coincides with $\vv{PL}_1$ and the one of product hoops with $\vv{PL}^+_1$. Therefore Theorem \ref{theorem: categorical equivalence} suggests that any product hoop can be reconstructed starting from its Wajsberg-skeleton and radical making use of an external operation that, ideally, represents the implication between Boolean and cancellative elements. 

Recall that $\vv{PH}=\vv V(\alg \L_1^+ \oplus \alg C_\omega )$ which is the variety generated by liftings of cancellative hoops. Hence in this case $m(x)=(x \to x^2)\to x$ is a Boolean element, i.e. $m(x)=m(x)^2$. Indeed, if $x \in \alg \L_1^+$, then $x=1$ or $x=0$ getting $m(x)=1$ or $m(x)=0$ which are Boolean elements while if $x \in \alg C$, then $m(x)=1$ which is again a Boolean element. Notice that this is enough since we are checking an equation. Hence, if $\alg A \in \vv{PH}$, then $$\vv M(\alg A)=\vv B(\alg A).$$ 
Observe that such equality simplifies a lot the description of product hoops by means of good triples. 

\begin{definition}
	A {\em PH-triple} is a good triple $(\alg W, \alg C, \to_e)$ such that $\alg W$ is a generalized Boolean algebra. Moreover, a {\em PH-morphism pair} is a good morphism pair $(f,g): (\alg W, \alg C, \to_e)\to (\alg W', \alg C', \to_e')$ such that $W, W'$ are generalized Boolean algebras and $f:\alg W \to \alg W'$ is a homomorphism between generalized Boolean algebras.
\end{definition}
Notice that if $\alg A$ is a product hoop, then $(\vv B(\alg A), \vv C(\alg A), \to_e )$ where $\to_e$ is the restriction of the implication to the set $\vv B(A)\times \vv C(A)$ is a product triple and given $h: \alg P \to \alg P'$ a product hoops morphism, then $(h_{|_{\vv B(\alg P)}}, h_{|_{\vv C(\alg P)}})$ is a PH-morphism pair.

Let now $(\alg B, \alg C, \to_e)$ be a PH-triple; then the equivalence relation $\sim$ on $B \times C$ defining the domain of $\alg B \otimes_e \alg C$ is given by 
$$
(b,c)\sim (b',c') \mbox{ iff } b=b' \mbox{ and } h_b(c)=h_b(c') 
$$
Hence, given a PH-triple $(\alg B, \alg C, \to_e)$, one can define the algebra $\alg B \otimes_e \alg C= (B \times C/\sim, \odot , \Rightarrow, [1,1])$ where 
	\begin{align*}
		& [b, c] \odot [b',c']= [b \cdot b', c \cdot c']\\
		&[b, c] \Rightarrow [b',c']=[b \to b', h_{bb'}(c \to c')]
	\end{align*}

\begin{theorem}
	Let $(\alg B, \alg C, \to_e)$ be a PH-triple; then $\alg B \otimes_e \alg C$ is a product hoop.
\end{theorem}
\begin{proof}
	The fact that $\alg B \otimes_e \alg C$ is a product hoop follows from Theorem \ref{thm: from good triples to correct algebras}. The only thing to check is that the operations are well-defined. Notice that it suffices to check that the definitions of $\odot$ and $\Rightarrow$ coincide with the ones in Definition \ref{def: the algebra from a good triple}, since we will get the well-definideness via Lemma \ref{lemma: well def operation }. Notice that the definition of $\Rightarrow$ coincides with its analogous in Definition \ref{def: the algebra from a good triple}; thus it suffices to show 
	$$
	[b \cdot b', c \cdot c']=[b \cdot b', h_{bb'}(c \cdot c')\meet h_{b \to b'}(c' \to c)\meet h_{b' \to b}(c \to c')]
	$$
	By definition of $\sim$, it is enough to check that $$h_{(bb')}(c \cdot c')=h_{b b'}(h_{bb'}(c \cdot c')\meet h_{b \to b'}(c' \to c)\meet h_{b' \to b}(c \to c')).$$ Observe that the right hand side can be simplified as follows
   {\small
	\begin{align*}
	 h_{bb'}(h_{b b'}(c \cdot c'))\meet h_{bb'}(h_{b \to b'}(c ' \to c))\meet h_{bb'}(h_{b' \to b}(c \to c'))&=
		h_{b b'}(c \cdot c')\meet h_{b b'}(c' \to c)\meet h_{b b'}(c \to c')\\
		&=h_{b b'}(c \cdot c'),
	\end{align*}
	}
	where the first step follows from (E0) in Definition \ref{def: good triples}, the first equality follows from (E2) in Definition \ref{def: good triples} and by the hoop identity $x(x \to y)=x \meet y$ while the last one from the fact that if $x \leq y $, then $h_b(x)\leq h_b(y)$. 
\end{proof}

\subsection{Filters and congruences}
Filters are in bijective correspondence with congruences and so with epimorphisms up to isomorphism of the images. By the categorical equivalence, any homomorphism $h$ on $\alg A \in \PHn$ is uniquely determined by the pair $(f,g)$ where $f$ is the restriction of $h$ to the $\vv M(A)$ and $g$ is the restriction of $h$ to $\vv C(A)$. Moreover, $f$ and $g$ are not arbitrary, since they should satisfy the compatibility condition, i.e. $g(h_b(c))=h_{f(b)}(g(c))$ for any $b \in \vv B(\vv M(A))$ and $c \in \vv C(A)$. These facts suggest that a filter $F $ of $ \alg A$ has to be represented by $F_W=F \cap \vv M(A)$, $F_C=F \cap \vv C(A)$ where $F_W$ and $F_C$ are linked via a suitable property that has to represent the compatibility condition satisfied by the good morphism pairs. 

In the spirit of Definition 7.1 in \cite{MontagnaUgolini2015},
\begin{definition}\label{def: good filters pair}
	Let $\alg T=(\alg W, \alg C, \to_e)$ be a good triple. A {\em good filter pair} is a pair of filters $(F_1, F_2)$ where $F_1$ is a filter for $\alg W$, $F_2$ is a filter for $\alg C$ and for any $a \in F_1$ and $c \in C$,
	$$
h_{b(a)}(c)\in F_2 \Longrightarrow c \in F_2.
	$$
\end{definition}

We would like to show that any filter $F$ of an algebra $\alg A \in \PHn$ corresponds to a good filter pair and vice versa. Hence, as in \cite{MontagnaUgolini2015},

\begin{theorem}
Let $\alg A$ be an algebra in $\PHn$, then 
	\begin{enumerate}
		\item for any filter $F$ of $\alg A$, the pair $(F \cap \vv M(\alg A), F \cap \vv C(\alg A))$ is a good filter pair. Moreover, $F=\{w \meet c \ | \ w \in F \cap \vv M(\alg A) \mbox{ and } c \in F \cap \vv C(\alg A))$. 
		\item for every good filter pair $(F_1, F_2)$ of $(\vv M(\alg A), \vv C(\alg A),\to_e )$, the set $F_1 \meet F_2=\{ w \meet c \ | \ w \in F_1 \mbox{ and } c \in F_2 \}$ is a filter for $\alg A$.
	\end{enumerate}
\end{theorem}
\begin{proof}
	We will follow the same strategy as the proof of Theorem 7.1 in \cite{MontagnaUgolini2015}.
		
	Let us start showing that point 1 holds. To lighten the notation, let us denote with $F_W$, the intersection $F \cap \vv M(A)$ and with $F_C$, $F \cap \vv C(A)$. Notice that since $F$ is a filter, if $w \in F$, then $b(w) \in F$ since $b(w)=w^{n}$ and filters are closed under products. 
	Keeping this in mind, let us show that $(F_W, F_C)$ is a good filter pair. By definition and by the fact that $\vv M(\alg A)$ and $\vv C(\alg A)$ are closed under operations, $F_W$ and $F_C$ are filters; thus it is left to show that given $w \in F_W$ and $c \in C$ if $h_{b(w)}(c)\in F_C$, then $c \in F_C$. Let $w \in F_W$; then $b(w)\in F_W$, since it is a filter, and so $b(w)\theta_F 1$. Moreover, if we suppose that $h_{b(w)}(c) \in F_C$, then $h_{b(w)}(c)\theta_F 1$ which implies
	$$
	h_{b(w)}(c)\theta_F h_{b(1)}(c)=c.
	$$
	Hence $c \in F_C$ as wished.
	
	To show that $F=\{w \meet c \ | \ w \in F \cap \vv M(\alg A) \mbox{ and } c \in F \cap \vv C(\alg A)\}$, notice first that if $w \in F_W$ and $c \in F_C$, then $w, c \in F$ which gives that $w \meet c \in F$ since it is a filter for $\alg A$. Conversely if $x \in F$, then $x = w(x) \meet c(x)$ with $w(x) \in \vv M(A)$ and $c(x)\in \vv C(A)$; so in particular, $w(x)\in F_W$ and $c(x)\in F_C$.
	
	It is left to show that point 2 is true. To do so, we need first a technical result: 
\begin{claim}
	Let $w \meet c = w' \meet c'$; then if $w \in F_1$ and $c \in F_2$, then $w' \in F_1$ and $c' \in F_2$.
\end{claim}
\begin{proof}
Recall that $[w, c]=[w',c']$ iff $w=w'$ and $h_{b(w)}(c)=h_{b(w)}(c')$; hence $w \meet c = w' \meet c' $ iff $w=w'$ and $h_{b(w)}(c)=h_{b(w)}(c')$. With this in mind, if $w \in F_1$, then $w' \in F_1$; thus it is left to show that if $c \in F_2$ then $c' \in F_2$. Since $w \in F_1$, $b(w)=w^n \in F_1$ and, by the ordering and the fact that $F_2$ is a filter, $h_{b(w)}(c)=h_{b(w)}(c') \in F_2$. Hence, by the fact that $(F_1, F_2)$ are good filter pairs $c' \in F_2$ as wished. 
\end{proof}
To show that $F_1 \meet F_2$ is a filter, first notice that $1 \in F_1 \meet F_2$. Moreover, suppose that $x , x \to y \in F_1 \meet F_2$, then $x=w \meet c$, $x \to y = w' \meet c'$ and $y=w'' \meet c''$. 

By Claim 2 of Theorem \ref{theorem: categorical equivalence} and the fact that any element in a $\PHn$-algebra can be written as $x=w(x)\meet c(x)$,  $$x \to y = w' \meet c' =(w \to w'')\meet (h_{b(w)b(w'')}(c \to c''))$$ where $w \to w'' \in \vv M(\alg A)$ and $h_{b(w)b(w'')}(c \to c'') \in \vv C(\alg A)$. Thus, by the previous claim,  $w \to w'' \in F_1$ and $h_{b(w)b(w'')}(c \to c'')\in F_2$. Finally, since $w, w \to w'' \in F_1$, $w'' \in F_1$ as well as $b(w)\cdot b(w'')$ which gives us that $c, c \to c'' \in F_2$ (by the fact that $(F_1, F_2)$ is a good filter pair) getting $c'' \in F_2$. Hence $y = w'' \meet c'' \in F_1 \meet F_2$ as wished.
\end{proof}

Residuated lattices are $1$-regular, meaning that congruences are completely determined by the classes of $1$, which, in particular, are filters. We would like to see that the correspondence between filters and congruences holding on the algebraic side, holds also for good triples. 

The definitions of morphisms and of filters for good triples suggest the following definition for congruences.

\begin{definition}
	Given a good triple $(\alg W, \alg C, \to_e)$, a pair $(\theta_1,\theta_2)$ is a \emph{good congruence pair}
if and only if $\theta_1$ is a congruence of $W$, $\theta_2$ is a congruence of $C$, and for any $b \in \vv B(W)$ and $c \in C$,
\begin{equation*}
b\mathrel{\theta_1}1
\Longrightarrow h_b(c)\mathrel{\theta_2}c.
\end{equation*}
\end{definition}

We are then ready to show that given a good triple, good filter pairs correspond to good congruence pairs.

\begin{lemma}
	Let $\alg G=(\alg W, \alg C, \to_e)$ be a good triple.
	\begin{enumerate}
		\item Let $(F_1, F_2)$ be a good filter pair for $\alg G$; then it corresponds to the good congruence pair $(\theta_1, \theta_2)$ where $\theta_1$ is the congruence corresponding to $F_1$ and $\theta_2$ is the one corresponding to $F_2$.
		\item Let $(\theta_1, \theta_2)$ be a good congruence pair for $\alg G$; than it corresponds to the good filter pair $(F_1, F_2)$ where $F_1$ is the filter arising from $\theta_1$ while $F_2$ is the one coming from $\theta_2$.
	\end{enumerate} 
\end{lemma}
\begin{proof}
Let us first show point $1$. Suppose that $(F_1, F_2)$ is a good filter pair; then recall that, by definition, \begin{align*}
\theta_1
&= \{(a,b)\in W^2 :
a\to b,\ b\to a\in F_1\},\\
\theta_2
&= \{(a,b)\in C^2 :
a\to b,\ b\to a\in F_2\}.
\end{align*}
and $\theta_1$ is a congruence for $\alg W$ while $\theta_2$ is a congruence for $\alg C$. Thus, it suffices to show that for any $b \in \vv B(W)$ and $c \in C$,
$b\mathrel{\theta_1}1\Longrightarrow h_b(c)\mathrel{\theta_2}c$. To do so we first notice the following: if $b\in F_1\cap \vv B(W)$, then $h_b(c)\mathrel{\theta_2}c$ for every $c\in C$. Indeed, suppose that $b\in F_1\cap \vv B(W)$. Since $h_b(c)\geq c$, we have $c\to h_b(c)\in F_2$. Moreover, by the definition of a good filter pair, since $h_b\bigl(h_b(c)\to c\bigr)=1\in F_2$, we obtain
$h_b(c)\to c\in F_2$. Therefore $h_b(c)\mathrel{\theta_2}c$.

Now, if $b\mathrel{\theta_1}1$ and $b\in \vv B(W)$, then $b\to1,\ 1\to b\in F_1$.
Thus $b\in F_1\cap \vv B(W)$, and, by the above observation, $h_b(c)\mathrel{\theta_2}c$ for every $c\in C$. Hence $(\theta_1,\theta_2)$ is a good congruence pair.

Let us then show that point (2) holds. Let  $(\theta_1,\theta_2)$ be a
good congruence pair; then
\[
F_1=[1]_{\theta_1}
\qquad\text{and}\qquad
F_2=[1]_{\theta_2}.
\]
Notice that $F_1$ is a filter for $\alg W$ and $F_2$ is a filter for $\alg C$; thus it remains to show that for every $a\in F_1$ and $c\in C$, $h_{b(a)}(c)\in F_2 \Longrightarrow c\in F_2$.

Suppose that $a\in F_1$, then $a\mathrel{\theta_1}1$, getting $b(a)\mathrel{\theta_1}1$ and since $(\theta_1,\theta_2)$ is a good
congruence pair, it follows that $ h_{b(a)}(c)\mathrel{\theta_2}c$. Moreover, if $h_{b(a)}(c)\in F_2$, then $h_{b(a)}(c)\mathrel{\theta_2}1$; thus, by transitivity, $c\mathrel{\theta_2}1$, and therefore $c\in F_2$.
\end{proof}

\section{Conclusions}
In this work we studied the variety $\PHn$ and its relation with $\PAn$, for any $n \in \mathbb N$. In particular, we proved that starting from an algebra $\alg A$ in a variety $\PHn$ for some $n\in \mathbb N$, it is possible to freely reconstruct an algebra in $\PAn$ of which $\alg A$ is the $0$-free subreduct. 
As a main result, in the spirit of \cite{BusanicheMarcosUgolini19}, we proved that for any $n \in \mathbb N$, every algebra in $\PHn$ can be reconstructed staring from its Wajsberg skeleton, its radical and an external operation that, intuitively, represents the implication between Boolean elements and elements belonging to the radical of the algebra. Moreover, we lifted such description to a categorical equivalence between the algebraic category associated to $\PHn$ and the one of good triples. This description highly relies on the fact that, for any $n \in \mathbb N$, the variety $\PAn$ has an MV-retraction term that can be written in positive language. Lastly, we showed some applications arising from the above mentioned categorical equivalence. 

As future works, a primary goal would be to find a way to understand when the MV-retraction term as well as the term describing the elements of the radical in a variety $\vv V$ of $n$-generalized rotations can be written in positive language. Indeed, in case it would be possible, one could try to describe the class of its $0$-free subreducts via triples (or quadruples) as in the case studied in this work. Moreover, it would be interesting to leverage such triple description in addressing other structural problems arising from the study of the class of varieties $\PHn$. Moreover, starting from the description of good filter pairs, it would be stimulating to get some topological insights for these classes of algebras, in the spirit of \cite{FussnerUgolini}.


\begin{thebibliography}{99}

\bibitem{ACV2010}
Abad, M.,Casta\~ no, D., Varela, J.: MV-closures of Wajsberg hoops and applications. Algebra Universalis 64, 213--230, (2010).

\bibitem{AglianoMontagna03}
Aglain\`o, P., Montagna, F.: Varieties of BL-algebras I: general properties,Journal of Pure and Applied Algebra, 181, 2, 105-129, 2003.

\bibitem{AglianoFerrerimMontagna2007}
Aglian\`o, P., Ferreirim, I.M.A., Montagna, F.: Basic hoops: An algebraic study of continuous t-norms. Studia Logica \textbf{87}(1), 73--98, (2007).

\bibitem{AglianoManfucci26}
Aglian\`o, P., Manfucci, F.: Structural completeness in basic hoops and BL-algebras. Journal of Logic and Computation, 36(7).



\bibitem{AglianoUgolini23}
Aglian\`o, P., Ugolini, S.: Projectivity and unification in substructural logics of generalized rotations. International Journal of Approximate Reasoning \textbf{153}, 172--192, (2023).




\bibitem{AguzzoliFlaminioUgolini} Aguzzoli, S., Flaminio, T., Ugolini, S.: Equivalences between subcategories of MTL-algebras via Boolean algebras and prelinear semihoops. J. Log. Comput. 27(8): 2525--2549, (2018).

\bibitem{BCGJT}
 Bahls P., Cole J., Galatos N.,  Jipsen P., Tsinakis C.: Cancellative residuated lattices, Algebra Universalis 50, 83--106, (2003).

  
\bibitem{BF00}
Blok, W.J., Ferreirim, I.M.A.: On the structure of hoops. Algebra Universalis \textbf{43}, 233--257, (2000).

\bibitem{BP89}
Blok, W.J., Pigozzi, D.: Algebraizable Logics, Vol.396, 396, Memoirs of the American Mathematical Society, Providence January (1989).

\bibitem{BlountTsinakis}
Blount K., Tsinakis C.: The structure of residuated lattices, Internat. J. Algebra Comput. 13, no. 4, 437--461, (2003).

\bibitem{BurrisSank}
Burris, S., Sankappanavar, H.P.: A course in Universal Algebra. Springer-Velag, New York, (1981).


\bibitem{BusanicheMarcosUgolini19}
Busaniche, M., Marcos, M., Ugolini, S.: Representation by triples of algebras with an MV-retract. Fuzzy Sets and Systems 369, 82--102 (2019).


 \bibitem{ChenGratzer}
 Chen C. C., Gr\"atzer G.: Stone Lattices. I: Construction Theorems, Canad. J. Math. 21, 884--994, (1969).

\bibitem{CDM}
Cignoli R.,  D'Ottaviano I. M. L.,  Mundici D.: Algebraic foundations of many-valued reasoning, Kluwer, (2000).

\bibitem{CEG2000}
Cignoli, R., Esteva, F., Godo, L. et al.: Basic Fuzzy Logic is the logic of continuous t-norms and their residua. Soft Computing 4, 106--112 (2000).

\bibitem{CignoliTorrens2000}
Cignoli, R., Torrens, A.: An algebraic analysis of product logic. Multiple Valued Logic \textbf{5}, 45--65 (2000).

\bibitem{CignoliTorrensCH}
Cignoli, R., Torrens, A.: Free cancellative hoops. Algebra Universalis \textbf{43}, 213--216, (2000).

\bibitem{CT06}
Cignoli, R., Torrens, A.: Free Algebras in varieties of Glivenko MTL-algebras satisfying the equation $2(x^2) = (2x)^2$. Studia Logica \textbf{83}, 157--181, (2006).

\bibitem{CignoliTorrens12}
Cignoli, R., Torrens, A.: Varieties of Commutative Integral Bounded Residuated Lattices Admitting a Boolean Retraction Term, Studia Logica 100: 1107--1136, (2012).


\bibitem{CJT}
Chang C. C., J\'onsson B., Tarski A.: Refinement properties for relational structures, Fund. Math. 54, 249--281, (1964).


\bibitem{Comer}
Comer S.: Representations by algebras of sections over Boolean spaces, Pacific Journal of Mathematics 38, 29--38 (1971).



\bibitem{FerreirimPhD}
 Ferreirim I.M.A.: On varieties and quasi varieties of hoops and their reducts, PhD thesis, University of Illinois at Chicago, (1992).


\bibitem{FussnerUgolini}
Fussner, W., Ugolini, S.: A topological approach to MTL-algebras. Algebra Universalis \textbf{80}(38), (2019).


\bibitem{GJKO}
Galatos, N., Jipsen, P., Kowalski, T., and Ono, H.: Residuated Lattices: An Algebraic Glimpse at Substructural Logics. Studies in Logics and the Foundations of Mathematics \textbf{151}, Elsevier, Amsterdam, The Netherlands, (2007).



\bibitem{GiustariniManfucciUgolini25}
Giustarini, V., Manfucci, F., Ugolini, S.: Free Constructions in Hoops via $\ell$-Groups. Stud Logica 113, 1317-1365 (2025).


\bibitem{Ha98}
H{\'a}jek, P.: Metamathematics of fuzzy logic. Trends in Logic- Studia Logica Library, no. 4, Kluwer Academic Publ., Dordrecht, Boston, London, (1998).


\bibitem{Jenei00}
Jenei, S.:  Structure of left-continuous triangular norms with strong induced negations (I) Rotation construction. Journal of Applied Non-Classical Logics, 10(1), 83-92. 

\bibitem{Jenei03}
Jenei S.: On the structure of rotation-invariant semigroups, Archive for Mathematical Logic, 42 (5), 489--514, (2003).
 

 
  
\bibitem{MontagnaUgolini2015}
Montagna, F., Ugolini, S.: A categorical equivalence for product algebras. Studia Logica \textbf{103}(2), 345--373, (2015).

\bibitem{Mundici86}
Mundici D.: Interpretation of AFC$^*$-algebras in \L ukasiewicz sentential calculus, Journal of Functional Analysis, 65, 15--63, (1986).


 
\bibitem{UgoliniPhD}
Ugolini, S.: Varieties of residuated lattices with an MV-retract and an investigation into state theory, PhD Thesis, University of Pisa, (2018).



\end{thebibliography}
\end{document}